\documentclass{amsart}

\usepackage{tikz}
\usepackage{tikz-3dplot}
\usetikzlibrary{3d}
\newif\ifshowcellnumber
\showcellnumbertrue

\usepackage{xcolor}

\usepackage[brazilian,activeacute,english]{babel}
\usepackage[utf8]{inputenc}
\usepackage{amsmath,amssymb,amsthm,latexsym}
\usepackage{enumerate}
\usepackage{color}
\usepackage[all]{xy}

\newcommand{\f}{\textit k}

\DeclareMathOperator{\vspan}{span}

\newtheorem{teo}{Theorem}
\newtheorem{prop}{Proposition}

\newtheorem{example}{Example}
\newtheorem{defin}{Definition}
\newtheorem{fact}{Fact}

\title{The associative algebra of hypermatrices}

\author{E. O. Quintero Vanegas}
\address{ Departamento de Matem\'atica - Universidade Federal do Amazonas\\ Manaus - AM, Brazil} 
\email{eoquinterov@ufam.edu.br}

\begin{document}
\allowdisplaybreaks

\definecolor{R}{RGB}{255,0,0}
\definecolor{RC}{RGB}{255,192,200}
\definecolor{Y}{RGB}{255,255,0}
\definecolor{YC}{RGB}{250,250,170}
\definecolor{B}{RGB}{0,0,255}
\definecolor{BC}{RGB}{150,150,255}
\definecolor{W}{RGB}{255,255,255}

\newcommand{\TikZRubikFaceLeft}[9]{\def\myarrayL{#1,#2,#3,#4,#5,#6,#7,#8,#9}}
\newcommand{\TikZRubikFaceRight}[9]{\def\myarrayR{#1,#2,#3,#4,#5,#6,#7,#8,#9}}
\newcommand{\TikZRubikFaceTop}[9]{\def\myarrayT{#1,#2,#3,#4,#5,#6,#7,#8,#9}}
\newcommand{\BuildArray}{\foreach \X [count=\Y] in \myarrayL%
{\ifnum\Y=1%
\xdef\myarray{"\X"}%
\else%
\xdef\myarray{\myarray,"\X"}%
\fi}%
\foreach \X in \myarrayR%
{\xdef\myarray{\myarray,"\X"}}%
\foreach \X in \myarrayT%
{\xdef\myarray{\myarray,"\X"}}%
\xdef\myarray{{\myarray}}%
}

\begin{abstract}
Matrix algebra has long been a basis of modern mathematics, with fundamental applications across physics, computer science, statistics, and numerous other fields. Its power lies in the capacity to represents linear transformations, systems of equations, operators, and multilinear relationships in a structured and computationally efficient way. In particular, the associative nature of matrix multiplication brought about the development of a deep and well-established algebraic theory.

In this context, the generalization of matrix algebra to higher-dimensional structures, known as hypermatrices (or multidimensional tensors), offers a natural and powerful extension of classical matrix concepts. Given two hypermatrices $(a_I)$ and $(b_J)$ of dimensions $(m_1,m_2,\dots,m_d)$ and $(m_d,m_2,\dots,m_{d-1},n_d)$ respectively, we introduce an associative multiplication of hypermatrices of order $d$. This new operation generalizes standard matrix multiplication (the case $d=2$) to higher dimensions in a consistent and meaningful way.

Furthermore, if $m_i=n_d=m$ for all $i\leq d$, we define the associative cubical hypermatrix algebra of order $d$. Unlike the classical matrix algebra, which is simple for $d=2$, this generalized algebra is not simple in general. Nevertheless, it retains many desirable algebraic properties and opens new avenues for research. Moreover, this product recovers the classical Segre outer product, which plays a significant role in algebraic geometry and tensor theory. With this structure, several important subalgebras emerge naturally, such as the upper triangular hypermatrix subalgebra, which generalizes the well-known upper triangular matrix algebra.

Finally, for $d\geq2$, this product enables the definition of the associative incidence algebra of order $d$, associated with locally finite partially ordered sets. This construction generalizes classical incidence algebras, providing new algebraic tools for studying posets, combinatorial structures, and their representations.

In summary, the algebra of hypermatrices constitutes a rich and promising generalization of classical matrix theory. It not only extends known concepts but also introduces new algebraic frameworks for analyzing higher-order structures, opening the way for theoretical developments and practical applications in multiple domains.
\end{abstract}

\date{}



\maketitle
\tableofcontents

\section{Introduction}

Since their emergence in the nineteenth century, matrices have provided a fundamental framework for the development of linear algebra and its diverse applications. The modern concept of matrix was introduced by James Joseph Sylvester in~\cite{Sylve50} "\textit{we must commence, not with a square, but with an oblong arrangement of terms consisting, suppose, of m lines and n columns.}". A few years later, in 1858~\cite{Cayley58}, Arthur Cayley formalized the principal operations and properties of these objects. In so doing, he laid the groundwork for the algebraic treatment of matrices.

In the 1840s and 1850s, hyperdeterminants were already part of the mathematical language employed by Cayley~\cite{Cayley48}. As mathematics advanced toward greater abstraction and embraced higher dimensions, it became natural to generalize matrices to objects characterized by more than two indexes: the tensors and hypermatrices. The expression, tensors are to hypermatrices as linear transformations are to matrices will be clear in Section~\ref{Sec2}.

Ricci and Levi-Civita formalized the tensors in~\cite{Ricci00} as a tool for the study of geometry in differential varieties. The systematic formalism of tensors given by Ricci and Levi-Civita became essential to develop the General Relativity of Albert Einstein~\cite{Einstein15}. He used tensors as geometric objects that extend the concept of matrices. Tensors find numerous applications in physics, such as the stress tensor, which captures the distribution of energy, momentum, and internal forces within a material, and the electromagnetic field tensor, which unifies electric and magnetic fields into a single antisymmetric object. Beyond physics, tensors are also fundamental in fields like machine learning, computer vision, and signal processing, where they provide a natural and efficient way to represent and manipulate multidimensional data~\cite{Kolda09}. In Chemistry, tensors play a very important role, especially in describing how molecules respond to external fields. Some concrete examples include are the Polarizability tensor, the moment of inertia tensor, the quadrupole moment tensor, among others~\cite{Helga00}. 

Throughout history, hypermatrices have appeared in various scientific fields, yet often without a systematic algebraic framework comparable to matrix algebra. It was not until the 1990s that Bhattacharya and Mesner introduced an $n$-ary operation on hypermatrices~\cite{Bhatta90}, an advance that marked the beginning of a systematic algebraic development of hypermatrix theory. In this way, Lek-Heng Lim and Liqun Qi studied the notions of eigenvalues for tensors~\cite{Lim05,Qi07}, and those studies opened new windows to understand the classical tools of linear algebra in objects of superior order~\cite{Ding15,Gnang17}. 

Despite this recent expansion of the theory, many concepts can not be directly transferred from matrices to hypermatrices, partly because the existing multiplication is an $n$-ary operation rather than a binary one. In this context, we aim to introduce an associative binary multiplication of hypermatrices of order $d$ which results in a generalization of the classical matrix product ($d=2$). The multiplication we define here not only generalizes the matrix product, but also the Segre outer product and, consequently, the tensor product of matrices. 

It is well-known that for any $\sigma \in S_d$, where $d\geq2$, one can define a transpose hypermatrix corresponding to $\sigma$. However, the multiplication we introduce here determines a unique notion of transpose for a hypermatrix, as it relies on a single non trivial permutation in $S_d$ that is compatible with the product.

Among the many applications of matrices and their operations, matrices also play an important role in discrete mathematics and theoretical computer science. A notable connection between linear algebra and the theory of partially ordered sets (posets) is provided by the concept of an incidence algebra. The incidence algebra associated with a poset is an associative unital algebra~\cite{Rota64}. When the poset is finite, its incidence algebra is isomorphic to a subalgebra of the algebra of upper triangular matrices, and moreover, the poset itself is uniquely determined by its incidence algebra~\cite{Stan70}. Although several generalizations of incidence algebras have been proposed, they typically lose the key feature that characterizes incidence algebras: their associativity~\cite{John24,Wake16}.

In mathematics, there is a continual effort to extend classical concepts to broader contexts. In this paper, we aim, among other goals, to introduce the notion of cubical hypermatrix algebra. Similar to matrix algebra, this algebra admits several interesting substructures, including the diagonal subalgebra, the upper and lower hypermatrix subalgebras, and the existence of a unique transpose element, among others. Once the upper hypermatrix subalgebra is defined, we then propose a generalization: incidence algebras of order $d$, which result isomorphic to subalgebras of the upper hypermatrix algebra of order $d$. 

Thus, this paper is organized as follows. In Section~\ref{Sec2}, we introduce the fundamental definitions and main results necessary for the remainder of the paper. We present the notion of hypermatrices together with several known products defined on them. Additionally, we provide key definitions and properties concerning posets and incidence algebras.

In Section~\ref{Sec3}, we introduce a new binary product of hypermatrices and examine its structure in the cases where the order of the hypermatrices is 3 and 4. We show that several known products arise as particular cases of this newly defined product. Furthermore, we prove that there exists a unique element $T\in S_d$ that is compatible with the product, the sense that $(AB)^T=B^TA^T$. The section ends by demonstrating that the product is associative.

Section~\ref{Sec4} examines several distinct hypermatrix algebras that can be defined. In the classical case, we have a single matrix algebra, however, due to the multidimensional nature of hypermatrices, it becomes possible to construct multiple associative hypermatrix algebras: we first define the general case where the product is closed, but the transpose is not well defined within the algebra. Then, by imposing certain restrictions, we define an associative algebra in which the transpose is well defined, although this algebra lacks a multiplicative identity. Finally, we introduce the cubical hypermatrix algebra $\mathfrak h^dM(m,\f)$, which is a unital associative algebra that also admits a unique transpose operation. 

Section~\ref{Sec5} explores several properties of the cubical hypermatrix algebra: we begin by showing that $\mathfrak h^dM(m,\f)$ is not a simple algebra. Next, we introduce various subalgebras of $\mathfrak h^dM(m,\f)$,  defined analogously to those in classical matrix algebra, including the diagonal subalgebra as well as the upper and lower triangular subalgebra. Similar to the classical case, we can to embed $\mathfrak h^dM(m-1,\f)$ into $\mathfrak h^dM(m,\f)$. The section concludes with the remarkable result that, as a consequence of the newly defined product, it is also possible to embed $\mathfrak h^dM(m,\f)$ into $\mathfrak h^{d+1}M(m,\f)$. 

Finally, in Section~\ref{Sec6}, we introduce the incidence algebra of order $d$ associated with a poset, which generalizes the classical incidence algebra. Furthermore, by using the fact that upper triangular hypermatrices form an algebra, we show that the incidence algebra of order $d$ is isomorphic to a subalgebra of the upper triangular hypermatrix algebra.

\section{Preliminaries}
\label{Sec2}

\subsection{A briefly motivation}

Consider the incidence algebra of a poset $\mathcal P$. The product in this algebra, roughly speaking, relies on the existence of a unique path between two comparable elements. It is well known that the incidence algebra of a finite poset is isomorphic to a subalgebra of the algebra of upper triangular matrices. But what happens if there is more than one path? What if a path between two comparable elements is labeled by a third element, or even by several additional elements? These questions motivate the introduction of the associative cubical hypermatrix algebra of order $d$.

\subsection{Hypermatrices}
Consider $V_{1},\dots,V_{d}$ being $\f$-vector spaces such that $\dim_{\f} V_{l}=m_{l}$ and fix $\mathcal B_{l}=\{v^l_{j}\}$ a basis for $V_l$. The tensor product of the vector spaces $V_l$ has a basis $\{v^1_{j_1}\otimes v^2_{j_2}\otimes\cdots\otimes v^d_{j_d}\ |\ v_{j_l}^{l}\in B_l\}$. Thus, for any $T\in V_{1}\otimes\dots\otimes V_{d}$, we can represent $T$ as a linear combination 
\[
T=\sum_{j_1,j_2,\dots,j_d}a_{j_1,j_2,\dots,j_d} (v^1_{j_1}\otimes v^2_{j_2}\otimes\cdots\otimes v^d_{j_d})
\]
for $a_{j_1,j_2,\dots,j_d}\in\f$. Using linear algebra notation and setting by $B=\{B_i\}$, for $j_i\leq m_i$, we can represent the tensor $T$ as:
\[
[T]_{B}=(a_{j_1,j_2,\dots,j_d}).
\]

In the particular case, with $d=2$ we have just matrices. 

\begin{defin}
Consider $m_i$ positive integers for any $i\leq d$. Define the vector space of hypermatrices of order $d$ as
\[
\f^{m_1\times m_2\times \dots\times m_d}=\{(a_{j_1,j_2,\dots,j_d}) |\, a_{j_1,j_2,\dots,j_d}\in\f,\ j_i\leq m_i\}
\]
where 
\begin{align*}
(a_{j_1,j_2,\dots,j_d}) +(b_{r_1,r_2,\dots,r_d}) &=(a_{j_1,j_2,\dots,j_d}+b_{j_1,j_2,\dots,j_d}),\\
\lambda (a_{j_1,j_2,\dots,j_d})&= (\lambda a_{j_1,j_2,\dots,j_d}).
\end{align*}
\end{defin}

Note that $\dim \f^{m_1\times m_2\times \dots\times m_d}= m_1m_2\cdots m_d$ and a natural (or standard) basis is $\{E_{j_1,j_2,\dots,j_d}\}$ where  $E_{j_1,j_2,\dots,j_d}$ is the hypermatrix with 1 in the $(j_1,j_2,\dots,j_d)$-coordinate and 0 everywhere else.

In the particular case $m_1=m_2=\dots=m_d=m$, the hypermatrix $A\in \f^{m\times m\times \dots\times m}$ is called cubical or hypercubical of order $d$ and dimension $m$. Since our plan is to define the algebra of hypermatrices of dimension $m$ and order $d$, set $\f^{m\times m\times \dots\times m}$ by $\f^{\overrightarrow{m}}$.

We can find some products of hypermatrices in the literature, some of them being a generalization of the matrix multiplication. 

The Hadamard product between the hypermatrices $A=(a_{i_1,\dots,i_n}),\ B=(b_{i_1,\dots,i_n})\in\f^{m_1\times m_2\times\dots m_d}$ generalizes the Hadamard product for matrices, and it is defined as
\[
(AB)_{i_1,\dots,i_n}=(a_{i_1,\dots,i_n}b_{i_1,\dots,i_n}).
\]

The Segre outer product of vectors $v\in\f^m,\ w\in\f^n$ and $z\in\f^l$ is defined as the hypermatrix $A\in\f^{m\times n\times l}$ such that
\[
(v\otimes w\otimes z)_{i,j,k}=v_iw_jz_k.
\]

Note that Segre outer product is a generalization of tensor product, however it modifies the degree of the hypermatrix. The Segre outer product can be extended to hypermatrices in the following way: Let $A\in \f^{m_1\times m_2\times\dots\times m_d}$ and $B\in\f^{n_1\times n_2\times \dots\times n_r}$. The outer product between the hypermatrices $A$ and $B$ is an hypermatrix of order $d+r$ such that
\[
(A\otimes B)_{i_1,i_2,\dots,i_d,j_{1},\dots j_{r}}=a_{i_1,i_2,\dots,i_d}b_{j_1,j_2,\dots,j_r}.
\]




To define a product over hypermatrices that acts as the matrix multiplication when the order is $d=2$, we need the next definition.

\begin{defin}
Let $A^{(1)},\dots, A^{(d)}$ a $d-$tuple of hypermatrices. We say the $d-$tuple is BM-conformable if 
\begin{align*}
A^{(1)}&\in \f^{m_1\times l\times m_3\times \dots\times m_d},\\
A^{(2)}&\in \f^{m_1\times m_2\times l\times \dots\times m_d},\\
&\vdots\\
A^{(d-1)}&\in \f^{m_1\times m_2\times m_3\times \dots\times m_{d-1}\times l},\\
A^{(d)}&\in \f^{l\times m_2\times m_3\times \dots\times m_d},\\
\end{align*}
\end{defin}

From a $d-$tuple of BM-conformable hypermatrices $A^{(1)},\dots, A^{(d)}$, it is possible to define a $d-ary$ product.

\begin{defin}
Let $A^{(1)},\dots, A^{(d)}$ a $d-$tuple of BM-confromable hypermatrices and $B$ a cubic hypermatriz of order $d$ and dimension $l$. Define the general Bhattacharya-Mesner product as
\[
\begin{split}
C_{i_1,i_2,\dots,i_d}=Prod_B(A^{(1)},\dots, A^{(d)})_{i_1,i_2,\dots,i_d}\\
=\sum_{1\leq j_1,j_2,\dots j_d\leq l} a^{(1)}_{i_1,j_2,i_3,\dots,i_d}a^{(2)}_{i_1,i_2,j_3,\dots,i_d}&\dots a^{(d-1)}_{i_1,i_2,\dots,i_{d-1},j_d}a^{(d)}_{j_1,i_2,i_3,\dots,i_d}b_{j_1,j_2,\dots,j_d}
\end{split}
\]
resulting in $C$ a hypermatrix in $\f^{m_1\times m_2\times m_3\times \dots\times m_d}$.
\end{defin} 

This product, which we will called the generalized BM-product, is a generalization of the Bhattacharya-Mesner product, where $B_{j_1,j_2,\dots,j_d}=1$ if $j_1=j_2=\dots=j_d=1$, and 0 otherwise.

In the case of hypermatrices of order $d=2$, the Bhattacharya-Mesner product is just the multiplication of matrices. Another important fact about the generalized BM-product is that it is not associative. For instance,~\cite{Bhatta90} if the order is $d=3$, given $A_1,A_2,A_3,A_4$ and $A_5$, then 
\[
Prod(Prod(A_1,A_2,A_3),A_4,A_5)\neq Prod(A_1,A_2,Prod(A_3,A_4,A_5).
\]

Let $\sigma \in S_d$, the $\sigma-$transpose of $A\in \f^{m_1\times m_2\times \dots \times m_d}$ is the hypermatrix of order $d$ defined as
\[
(A^{\sigma})_{i_1,i_2,\dots,i_d}=A_{i_{\sigma(1)},i_{\sigma(2)},\dots,i_{\sigma(d)}}.
\]
Clearly, $A^{\sigma}$ is a hypermatrix in the space $\f^{m_{\sigma(1)}\times m_{\sigma(2)}\times \dots \times m_{\sigma (d)}}$. Thus, the concept of symmetric must be:

\begin{defin}
Let $A\in\f^{\overrightarrow{m}}$ a cubic hypermatrix of order $d$. $A$ is called symmetric if for any $\sigma\in S_d$, $A^{\sigma}=A$.
\end{defin}

From the definition of the BM-product, we obtain the next proposition:

\begin{prop}
Let $A^{(1)},\dots, A^{(d)}$ a $d-$tuple of BM-confromable hypermatrices and $\sigma\in S_d$. Then,
\[
Prod(A^{(1)},\dots, A^{(d)})^{\sigma}=Prod(A^{\sigma(1)},\dots, A^{\sigma(d)}).
\]
\end{prop}

\subsection{Posets}

We want to link the upper triangular subalgebra of hypermatrices with the partially ordered sets (Posets) in the last section. Thus, we will introduce the basic elements about the incidence algebras~\cite{Rota64}.

\begin{defin}
Let $\mathfrak P=(X,\leq)$ be a poset. We say that $\mathfrak P$ is locally finite if for any $x\leq y$ we have
\[
\#[x,y]=\#\{z\in X\ |\ x\leq z\leq y\}<\infty.
\]
\end{defin}

Given a locally finite poset, it is defined its incidence algebra as:

\begin{defin}
\label{Incidence}
Let $\mathfrak P=(X,\leq)$ be a locally finite poset and $R$ a commutative unital ring. The incidence algebra of $X$ over $R$ is 
\[
Inc(X,R)=\{f:X\times\ X\to R\ | \ f(x,y)=0, \text{ if }x\not\leq y\},
\]
where 
$(fg)(x,y)=\sum_{x\leq z\leq y}f(x,z)g(z,x)$.
\end{defin}

The multiplication on $Inc(X,R)$ gives:

\begin{prop}
The algebra $Inc(X,R)$ is an associative unitary algebra.
\end{prop}

If $\mathfrak P$ is finite, an interesting fact about the Incidence algebra is:
\begin{teo}
Let $0<|X|=n<\infty$. Then, $Inc(X,R)$ is isomorphic to a subalgebra of $UT_n(R)$, the upper triangular matrices.
\end{teo}




\section{Associative multiplication of hypermatrices}
\label{Sec3}

In this section, we present a binary multiplication of hypermatrices with some convenient dimensions. Firstly, we will do an analysis for hypermatrices of order 3. At the end of this section, we analise the general case. With the idea that a path passing through two poins is not unique, we define the product in the following way:

\begin{defin} 
\label{HProd}
Let $m_1,m_2,\dots,m_d,n_d$ positive integers. Consider $\mathcal A=\{E_{i_1,\dots,i_d}\}$ a basis for $\f^{m_1\times m_2\times \dots\times m_d}$ where $i_s\leq m_s$ and $\mathcal B=\{E_{j_1,\dots,j_d}\}$ a basis for $\f^{m_d\times m_2\times \dots\times m_{d-1}\times n_d}$ where $j_1\leq m_d\leq m_s$ for $2\leq s\leq d-1$, $j_s\leq m_s$ and, $j_d\leq n_d$. Define the product $m :\f^{m_1\times m_2\times \dots\times m_d}\times \f^{m_d\times m_2\times \dots\times m_{d-1}\times n_d}\longrightarrow \f^{m_1\times m_2\times \dots\times m_{d-1}\times n_d}$ as
\[
m(E_{i_1,\dots,i_d},E_{j_1,\dots,j_d})=\delta_{i_d,j_1}\bigg(\sum_{1\leq r<d}E_{i_1,i_2,\dots,i_r,j_{r+1},\dots,j_d}-\sum_{1\leq r<d-1}E_{i_1,i_2,\dots,i_r,j_{1},j_{r+2},\dots,j_d}\bigg).
\]
\end{defin}

If $A\in \f^{m_1\times m_2\times \dots\times m_d}$ and $B\in \f^{m_d\times m_2\times \dots\times m_{d-1}\times n_d}$, we set by $AB$ as $m(A,B)$. From the definition, it is easy to check that for any $t_s\leq m_s$ and $t_d\leq n_d$ holds
\begin{equation}
\label{ForInversion}
\begin{aligned}
(AB)_{t_1,\dots,t_d}&=\sum_{\substack {1\leq r<d\\ 1\leq l_s\leq m_s}}a_{t_1,\dots,t_r,l_{r+1},\dots l_{d}}b_{l_d,l_2,\dots,l_r,t_{r+1},\dots,t_d}\\
&\quad - \sum_{\substack {1\leq r<d-1\\ 1\leq l_s, j_s\leq m_s}}a_{t_1,\dots,t_r,l_{r+1},\dots,l_{d-1}, t_{r+1}}b_{t_{r+1},j_2,\dots,j_{r+1},t_{r+2},\dots,t_d} 
\end{aligned}
\end{equation}
where $A=(a_{i_1,\dots,i_d})$ and $B=(b_{j_1,\dots,j_d})$. Recall that we are setting by
\[
a_{t_1,\dots,t_r,l_{r+1},\dots,l_{d-1}, t_{r+1}}=b_{t_{r+1},j_2,\dots,j_{r+1},t_{r+2},\dots,t_d}=0
\]
if $t_{r+1}>m_d$.

Firstly, we analyze the product defined in the Equation~\ref{ForInversion} for some particular cases $d$, as well as we give examples of that construction. Note that for $d=2$, it is just the product for matrices. For $d=3$ and $d=4$ we obtain
\[
(AB)_{i,j,k}=\sum a_{i,j,s}b_{s,r,k}+ \sum a_{i,r,s}b_{s,j,k}-\sum a_{i,r,j}b_{j,s,k},
\]
and
\begin{align*}
(AB)_{i,j,k,l}&=\sum a_{i,j,k,r}b_{r,s,t,l}+ \sum a_{i,j,r,s}b_{s,t,k,l}+ \sum a_{i,r,s,t}b_{t,j,k,l}\\
& \quad-\sum a_{i,j,r,k}b_{k,s,t,l}-\sum a_{i,r,s,j}b_{j,t,k,l}.
\end{align*}

Note that this new multiplication has the Segre outer product as a particular case. Consider $A\in \f^{m_1\times m_2\times \dots\times m_d}$ and $B\in \f^{n_1\times n_2\times \dots\times n_{r-1}\times n_r}$. Firstly, we embed $A$ and $B$ in a bigger space of order $d+r$, i.e., now, $A\in \f^{m_1\times m_2\times \dots\times m_d\times 1\times \dots\times 1}$ and $B\in\f^{1\times \dots\times 1\times n_1\times n_2\times \dots\times n_r}$. Recall that from Definition~\ref{HProd} we need $m_{d+s}=n_s$ for any $s< r$. However, we are assuming that $a_{t_1,\dots,t_d,l_{1},\dots,l_{r}}=0$ everywhere there exists $s$ such that $l_s>1$. It is the same for the hypermatrix $B$. We will use this trick in the paper without do mention again.

The next example shows that Segre outer product is a particular case of multiplication in Definition~\ref{HProd}. Indeed,

\begin{example}
Let $A\in \f^{m_1\times m_2\times \dots\times m_d}$ and $B\in \f^{n_1\times n_2\times \dots\times n_r}$, both of them inside the space of order $d+r$ as described above. Thus,

\[\begin{aligned}
(AB)_{t_1,\dots,t_{d+r}}&=\sum_{\substack {1\leq v<d+r\\  l_s}}a_{t_1,\dots,t_v,l_{v+1},\dots l_{d}}b_{l_d,l_2,\dots,l_v,t_{v+1},\dots,t_{d+r}}\\
&\quad - \sum_{\substack {1\leq v<d+r-1\\l_s,j_s}}a_{t_1,\dots,t_v,l_{v+1},\dots,l_{d-1}, t_{v+1}}b_{t_{v+1},j_2,\dots,j_{v+1},t_{v+2},\dots,t_{d+r}}\\
&=\sum_{\substack { d<v<d+r\\ 1\leq l_s\leq n_s}}a_{t_1,\dots,t_v,1,\dots 1}b_{1,\dots 1,l_{d+1}\dots l_{v}, t_{v+1},\dots,t_{d+r}}\\
&\quad + a_{t_1,\dots,t_d,1,\dots 1}b_{1,1,\dots,1,t_{d+1},\dots,t_{d+r}}\\
&\quad +\sum_{\substack {1\leq v<d\\ 1\leq l_s\leq m_s}}a_{t_1,\dots,t_v,l_{v+1},\dots l_{d},1,\dots 1}b_{1,\dots 1,t_{v+1},\dots,t_{d+r}}\\
&\quad - \sum_{\substack {d\leq v<d+r-1\\ 1\leq j_s\leq n_s}}a_{t_1,\dots,t_v,1,\dots 1, t_{v+1}}b_{t_{v+1},1,\dots 1,j_{d+1},\dots,j_{v+1},t_{v+2},\dots,t_{d+r}}\\ 
&\quad - \sum_{\substack {1\leq v<d\\ 1\leq l_s\leq m_s}}a_{t_1,\dots,t_v,l_{v+1},\dots,l_{d-1}, t_{v+1}}b_{t_{v+1},j_2,\dots,j_{v+1},t_{v+2},\dots,t_{d+r}}. 
\end{aligned}
\]
Now, for any $v>d$ if $t_v>1$, then $a_{t_1,\dots,t_v,1,\dots 1}=a_{t_1,\dots,t_{v-1},1,\dots 1, t_{v}}=0$. Otherwise, $a_{t_1,\dots,t_{v-1},1,\dots 1}=a_{t_1,\dots,t_{v-1},1,\dots 1, t_{v}}$. Any case,  
\[
\begin{split}
\sum_{\substack { d<v<d+r\\ 1\leq j_s\leq n_s}}a_{t_1,\dots,t_v,1,\dots 1}b_{1,\dots 1,l_{d+1}\dots l_{v}, t_{v+1},\dots,t_{d+r}}&\\
-\sum_{\substack {d\leq v<d+r-1\\ 1\leq j_s\leq n_s}}a_{t_1,\dots,t_v,1,\dots 1, t_{v+1}}b_{t_{v+1},1,\dots 1,j_{d+1},\dots,j_{v+1},t_{v+2},\dots,t_{d+r}}&=0.
\end{split}
\]
Analogously, we have
\[
\begin{split}
\sum_{\substack {1\leq v<d\\ 1\leq l_s\leq m_s}}a_{t_1,\dots,t_v,l_{v+1},\dots l_{d},1,\dots 1}b_{1,\dots 1,t_{v+1},\dots,t_{d+r}}&\\
- \sum_{\substack {1\leq v<d\\ 1\leq l_s\leq m_s}}a_{t_1,\dots,t_v,l_{v+1},\dots,l_{d-1}, t_{v+1}}b_{t_{v+1},j_2,\dots,j_{v+1},t_{v+2},\dots,t_{d+r}}&=0.
\end{split}
\]
Thus, 
\[
(AB)_{t_1,\dots,t_{d+r}}=a_{t_1,\dots,t_d,1,\dots 1}b_{1,1,\dots,1,t_{d+1},\dots,t_{d+r}}=(A\otimes B)_{t_1,\dots,t_{d+r}}.
\]
\end{example}

Consider $A\in\f^{m_1\times m_2\times \dots\times m_d}$ and $\sigma \in S_d$. Recall that we understand by
\[
(A^{\sigma})_{i_1,i_2, \dots,i_d}=A_{i_{\sigma(1)},i_{\sigma(2)}, \dots,i_{\sigma(i_d)}}.
\]

In the previous section, we view how the BM-product is compatible with any one permutation of $S_d$. In our case, we will need only one permutation, and this unique permutation allows us to speak about the transpose of a hypermatrix.

\begin{defin}
Let $T\in S_d$ the permutation such that
\[
T=\prod_{s\leq d-s}(s\quad d+1-s).
\]
T will be called the reflected permutation of order d.
\end{defin}

Note that 
\[
(A^T)_{i_1,i_2, \dots,i_d}=A_{i_d,i_{d-1}, \dots,i_2,i_1},
\]
and for $d=2$, we obtain the transposition $T=(1 \quad 2)$ and $A^T$ is the classical transpose of the matrix $A$. 

\begin{defin}
Let $A\in\f^{m_1\times m_2\times  \dots\times m_d}$ and $T$ the reflected permutation of order $d$. The hypermatrix $A^T\in\f^{m_d\times m_{d-1}\times  \dots\times m_2\times m_1}$ is called the T-transpose hypermatrix of (order $d$ of) $A$.
\end{defin}

Now, we are able to show the analogous property between multiplication and transpose as a generalization for matrices.

\begin{prop}
Let $A\in\f^{m_1\times m_2\times \dots\times m_d}$ and $B\in\f^{m_d\times m_2\times \dots\times m_{d-1}\times n_d}$. Then
\[
(AB)^T=B^TA^T.
\]
\end{prop}

\begin{proof}
Firstly, note that $A^T\in\f^{m_d\times m_{d-1}\times \dots\times m_1}$ and $B^T\in\f^{n_d\times m_{d-1}\times \dots\times m_{2}\times m_d}$. So, $B^TA^T$ is defined. Furthermore, 
\begin{align*}
(AB)_{t_d,t_{d-1},\dots,t_1}&=\sum_{\substack {1< r\leq d\\ 1\leq l_s\leq m_s}}a_{t_d,\dots,t_r,l_{r-1},\dots l_{1}}b_{l_1,l_{d-1},\dots,l_r,t_{r-1},\dots,t_1}\\
&\quad - \sum_{\substack {1< r\leq d-1\\ 1\leq j_s\leq m_s}}a_{t_d,\dots,t_r,l_{r+1},\dots,l_{d-1}, t_{r-1}}b_{t_{r-1},j_2,\dots,j_{r+1},t_{r-2},\dots,t_1} \\
&=\sum_{\substack {1< r\leq d\\ 1\leq l_s\leq m_s}}(A^T)_{l_1,\dots,l_{r-1},t_r,\dots t_{d}}(B^T)_{t_1,\dots,t_{r-1},l_r,\dots,l_{d-1},l_1}\\
&\quad - \sum_{\substack {1< r\leq d-1\\ 1\leq l_s\leq m_s}}(A^T)_{t_{r-1},l_{d-1}\dots,l_{r+1},t_r,\dots,t_{d-1}, t_d}(B^T)_{t_1,\dots,t_{r-2},j_{r+1},\dots,j_2,t_{r-1}} \\
&=\sum_{\substack {1< r\leq d\\ 1\leq l_s\leq m_s}}(B^T)_{t_1,\dots,t_{r-1},l_r,\dots,l_{d-1},l_1}(A^T)_{l_1,\dots,l_{r-1},t_r,\dots t_{d}}\\
&\quad - \sum_{\substack {1< r\leq d-1\\ 1\leq l_s\leq m_s}}(B^T)_{t_1,\dots,t_{r-2},j_{r+1},\dots,j_2,t_{r-1}}(A^T)_{t_{r-1},l_{d-1}\dots,l_{r+1},t_r,\dots,t_{d-1}, t_d}\\
&=(B^TA^T)_{t_1,t_2,\dots,t_d}. 
\end{align*}
Since $(AB)^T_{t_1,t_2,\dots,t_d}=(AB)_{t_d,t_{d-1},\dots,t_1}$, we obtain our result.
\end{proof}

\begin{fact}
Note that $T$ is the only element of $S_d$ which is compatible with the multiplication. Indeed: Consider the spaces $\f^{m_1\times m_2\times \dots\times m_d}$ and $\f^{m_d\times m_2\times \dots\times m_{d-1}\times n_d}$ and let $\sigma\in S_d$ such that $\sigma\neq T$. Set by $j$ the minimal integer such that $\sigma(j)\neq d+1-j$, $1< r_j\leq m_j$ and $1<r\leq m_{d=1-j}$. Thus, $j\neq d+1-j$ and note that: 
\begin{align*}
E_{1,\dots,1,r_j,1,\dots,1}E_{1,\dots,1,r,1,\dots,1}&=\sum_{s<j}E_{1,\dots,1,r,1,\dots,1}\\
&+\sum_{j\leq s<d+1-j}E_{1,\dots,r_j,1,\dots,r,\dots,1}+\sum_{d+1-j\leq s<d}E_{1,\dots,r_j,1,\dots,1}\\
&-\sum_{s\leq j-1}E_{1,\dots,1,r,1,\dots,1}-\sum_{j\leq s<d-j}E_{1,\dots,1,r_j,1,\dots,r,1,\dots,1}\\
&-\sum_{d-j\leq s< d-1}E_{1,\dots,r_j,1,\dots,1}.
\end{align*}
Therefore, $E_{1,\dots,1,r_j,1,\dots,1}E_{1,\dots,1,r,1,\dots,1}=E_{1,\dots,1,r_j,1,\dots,1,r,1,\dots,1}$. An analogous calculation shows that
\[
E_{1,\dots,1,l,1,\dots,1}E_{1,\dots,1,t,1,\dots,1}=E_{1,\dots,1,l,1,\dots,1}+E_{1,\dots,1,t,1,\dots,1}+(-1)^{\delta}E_{1,\dots,1},
\]
where $l=\sigma(d+1-j)$, $t=\sigma(j)$ and $\delta=1$ when $t<l$, or $\delta=0$ when $l<t$. So, $\sigma$ is not compatible with the multiplication.
\end{fact}

For fixing the latter idea, consider the next example:

\begin{example}
Consider $\sigma=(1\ 4)$ the element in $S_4$. Thus,
\begin{align*}
E_{1,2,1,1}E_{1,1,3,1}&=E_{1,2,1,1}+E_{1,2,3,1}+E_{1,1,3,1}\\
&\quad-E_{1,2,1,1}-E_{1,1,3,1}\\
&=E_{1,2,3,1}.
\end{align*}
Then, $(E_{1,2,1,1}E_{1,1,3,1})^{\sigma}=E_{1,2,3,1}$. On the other hand,
\begin{align*}
E_{1,1,3,1}E_{1,2,1,1}&=E_{1,1,3,1}+E_{1,1,1,1}+E_{1,2,1,1}\\
&\quad-E_{1,1,1,1}-E_{1,1,1,1}\\
&=E_{1,1,3,1}+E_{1,2,1,1}-E_{1,1,1,1}.
\end{align*}
\end{example}

The property of $T$ to be the unique element of $S_d$ which is compatible with the product, allows us to define the following:

\begin{defin}
Let $A\in\f^{m_1\times m_2\times \dots\times m_d}$ such that $m_j=m_{d+1-j}$ for any $1\leq j\leq d$. $A$ is called T-symmetric if $A^T=A$.
\end{defin}

An easy consequence from the latter Proposition is:

\begin{prop}
Let $A\in\f^{m_1\times m_2\times \dots\times m_d}$ such that $m_j=m_{d+1-j}$ for any $2\leq j\leq d-1$. Then, $AA^T$ and $A^TA$ are T-symmetric hypermatrices.
\end{prop}

\begin{proof}
Since $(AA^T)^T=(A^T)^TA^T=AA^T$, then $AA^T$ is T-symmetric. It is analogous for $A^TA$.
\end{proof}

In a similar form, we can define the T-antisymmetric hypermatrices:

\begin{defin}
Let $A\in\f^{m_1\times m_2\times \dots\times m_d}$ such that $m_j=m_{d+1-j}$ for any $1\leq j\leq d$. The hypermatrix $A$ is called T-antisymmetric if $A^T=-A$.
\end{defin}

The properties described above, gives us many generalized properties from matrices. Before to give another example that the new product generalize, we proof the associativity in the case $d=3$.

\begin{prop}
The product from $\f^{m_1\times m_2\times m_3}\times \f^{m_3\times m_2\times m_4}\times \f^{m_4\times m_2\times m_5}$ to $\f^{m_1\times m_2\times m_5}$ is well defined. It means, the product is associative.
\end{prop}

\begin{proof}
It is enough to proof for the elements of the basis. Consider $E_{i,j,s}\in\f^{m_1\times m_2\times m_3},\ E_{t,u,v}\in\f^{m_3\times m_2\times m_4}$ and $E_{x,y,z}\in\f^{m_4\times m_2\times m_5}$. Then
\begin{align*}
(E_{i,j,s}E_{t,u,v})E_{x,y,z}&=\delta_{s,t}(E_{i,j,v}-E_{i,s,v}+E_{i,u,v})E_{x,y,z}\\
&=\delta_{s,t}(E_{i,j,v}E_{x,y,z}-E_{i,s,v}E_{x,y,z}+ E_{i,u,v}E_{x,y,z})\\
&=\delta_{s,t}\delta_{v,x}(E_{i,j,z}-E_{i,v,z}+E_{i,y,z}-E_{i,s,z}+E_{i,v,z}-E_{i,y,z}\\
&\qquad +E_{i,u,z}-E_{i,v,z}+E_{i,y,z})\\
&=\delta_{s,t}\delta_{v,x}(E_{i,j,z}-E_{i,s,z}+E_{i,u,z}-E_{i,v,z}+E_{i,y,z})\\
&=\delta_{s,t}\delta_{v,x}(E_{i,j,z}-E_{i,s,z}+E_{i,u,z}-E_{i,j,z}+E_{i,s,z}-E_{i,v,z}\\
&\qquad +E_{i,j,z}-E_{i,s,z}+E_{i,y,z})\\
&=\delta_{v,x}(E_{i,j,s}(E_{t,u,z}-E_{t,v,z}+E_{t,y,z}))\\
&=E_{i,j,s}(E_{t,u,v},E_{x,y,z}).
\end{align*}
\end{proof}

\begin{example}
From the last demonstration, we obtain that  
\begin{align*}
E_{i,1,j}E_{j,k,1}E_{1,l,m}=E_{i,k,m}-E_{i,j,m}+E_{i,l,m}.
\end{align*}

Thus,
\[
\sum_{1\leq j,k,l\leq 3}E_{i,1,j}E_{j,k,1}E_{1,l,m}=9\sum_{1\leq l\leq 3}E_{i,l,m},
\]
and
\[
\sum_{1\leq i,j,k,l,m\leq 3}E_{i,1,j}E_{j,k,1}E_{1,l,m}=9\sum_{1\leq i,l,m\leq 3}E_{i,l,m}.
\]

This is the well-known example represented by the next figure~\cite{Gnang21}: 

\TikZRubikFaceLeft
        {B}{BC}{BC}
        {B}{BC}{BC}
        {B}{BC}{BC}
\TikZRubikFaceRight
        {RC}{RC}{RC}
        {RC}{RC}{RC}
        {RC}{RC}{RC}
\TikZRubikFaceTop
        {Y}{Y}{Y}
        {YC}{YC}{YC}
        {YC}{YC}{YC}
\BuildArray

\pgfmathsetmacro\radius{0.1}
\tdplotsetmaincoords{70}{110}
\showcellnumberfalse

\begin{tabular}{ccccccc}
\begin{minipage}{0.2\linewidth}
\begin{tikzpicture}[scale=0.5]
 \clip (-3,-2.5) rectangle (3,2.5);
 \begin{scope}[tdplot_main_coords]
  \filldraw [canvas is yz plane at x=1.5] (-1.5,-1.5) rectangle (1.5,1.5);
  \filldraw [canvas is xz plane at y=1.5] (-1.5,-1.5) rectangle (1.5,1.5);
  \filldraw [canvas is yx plane at z=1.5] (-1.5,-1.5) rectangle (1.5,1.5);
  \foreach \X [count=\XX starting from 0] in {-1.5,-0.5,0.5}{
   \foreach \Y [count=\YY starting from 0] in {-1.5,-0.5,0.5}{
   \pgfmathtruncatemacro{\Z}{\XX+3*(2-\YY)}
   \pgfmathsetmacro{\mycolor}{\myarray[\Z]}
    \draw [thick,canvas is yz plane at x=1.5,shift={(\X,\Y)},fill=\mycolor] (0.5,0) -- ({1-\radius},0) arc (-90:0:\radius) -- (1,{1-\radius}) arc (0:90:\radius) -- (\radius,1) arc (90:180:\radius) -- (0,\radius) arc (180:270:\radius) -- cycle;
    \ifshowcellnumber
     \node[canvas is yz plane at x=1.5,shift={(\X+0.5,\Y+0.5)}] {\Z};
    \fi 
    \pgfmathtruncatemacro{\Z}{2-\XX+3*(2-\YY)+9}
    \pgfmathsetmacro{\mycolor}{\myarray[\Z]}
    \draw [thick,canvas is xz plane at y=1.5,shift={(\X,\Y)},fill=\mycolor] (0.5,0) -- ({1-\radius},0) arc (-90:0:\radius) -- (1,{1-\radius}) arc (0:90:\radius) -- (\radius,1) arc (90:180:\radius) -- (0,\radius) arc (180:270:\radius) -- cycle;
    \ifshowcellnumber
     \node[canvas is xz plane at y=1.5,shift={(\X+0.5,\Y+0.5)},xscale=-1] {\Z};
    \fi 
    \pgfmathtruncatemacro{\Z}{2-\YY+3*\XX+18}
    \pgfmathsetmacro{\mycolor}{\myarray[\Z]}
    \draw [thick,canvas is yx plane at z=1.5,shift={(\X,\Y)},fill=\mycolor] (0.5,0) -- ({1-\radius},0) arc (-90:0:\radius) -- (1,{1-\radius}) arc (0:90:\radius) -- (\radius,1) arc (90:180:\radius) -- (0,\radius) arc (180:270:\radius) -- cycle;
    \ifshowcellnumber
     \node[canvas is yx plane at z=1.5,shift={(\X+0.5,\Y+0.5)},xscale=-1,rotate=-90] {\Z};
    \fi 
    }
   }
 \end{scope}
\end{tikzpicture}   
\end{minipage}%
&
$\otimes\hspace{-0.4cm}$&
\begin{minipage}{0.2\linewidth}
\TikZRubikFaceLeft
        {B}{B}{B}
        {B}{B}{B}
        {B}{B}{B}
\TikZRubikFaceRight
        {R}{RC}{RC}
        {R}{RC}{RC}
        {R}{RC}{RC}
\TikZRubikFaceTop
        {Y}{YC}{YC}
        {Y}{YC}{YC}
        {Y}{YC}{YC}
\BuildArray

\begin{tikzpicture}[scale=0.5]
 \clip (-3,-2.5) rectangle (3,2.5);
 \begin{scope}[tdplot_main_coords]
  \filldraw [canvas is yz plane at x=1.5] (-1.5,-1.5) rectangle (1.5,1.5);
  \filldraw [canvas is xz plane at y=1.5] (-1.5,-1.5) rectangle (1.5,1.5);
  \filldraw [canvas is yx plane at z=1.5] (-1.5,-1.5) rectangle (1.5,1.5);
  \foreach \X [count=\XX starting from 0] in {-1.5,-0.5,0.5}{
   \foreach \Y [count=\YY starting from 0] in {-1.5,-0.5,0.5}{
   \pgfmathtruncatemacro{\Z}{\XX+3*(2-\YY)}
   \pgfmathsetmacro{\mycolor}{\myarray[\Z]}
    \draw [thick,canvas is yz plane at x=1.5,shift={(\X,\Y)},fill=\mycolor] (0.5,0) -- ({1-\radius},0) arc (-90:0:\radius) -- (1,{1-\radius}) arc (0:90:\radius) -- (\radius,1) arc (90:180:\radius) -- (0,\radius) arc (180:270:\radius) -- cycle;
    \ifshowcellnumber
     \node[canvas is yz plane at x=1.5,shift={(\X+0.5,\Y+0.5)}] {\Z};
    \fi 
    \pgfmathtruncatemacro{\Z}{2-\XX+3*(2-\YY)+9}
    \pgfmathsetmacro{\mycolor}{\myarray[\Z]}
    \draw [thick,canvas is xz plane at y=1.5,shift={(\X,\Y)},fill=\mycolor] (0.5,0) -- ({1-\radius},0) arc (-90:0:\radius) -- (1,{1-\radius}) arc (0:90:\radius) -- (\radius,1) arc (90:180:\radius) -- (0,\radius) arc (180:270:\radius) -- cycle;
    \ifshowcellnumber
     \node[canvas is xz plane at y=1.5,shift={(\X+0.5,\Y+0.5)},xscale=-1] {\Z};
    \fi 
    \pgfmathtruncatemacro{\Z}{2-\YY+3*\XX+18}
    \pgfmathsetmacro{\mycolor}{\myarray[\Z]}
    \draw [thick,canvas is yx plane at z=1.5,shift={(\X,\Y)},fill=\mycolor] (0.5,0) -- ({1-\radius},0) arc (-90:0:\radius) -- (1,{1-\radius}) arc (0:90:\radius) -- (\radius,1) arc (90:180:\radius) -- (0,\radius) arc (180:270:\radius) -- cycle;
    \ifshowcellnumber
     \node[canvas is yx plane at z=1.5,shift={(\X+0.5,\Y+0.5)},xscale=-1,rotate=-90] {\Z};
    \fi 
    }
   }
 \end{scope}
\end{tikzpicture}   

\end{minipage}%
&
$\otimes\hspace{-0.4cm}$
&
\begin{minipage}{0.2\linewidth}
\TikZRubikFaceLeft
        {BC}{BC}{BC}
        {BC}{BC}{BC}
        {B}{B}{B}
\TikZRubikFaceRight
        {RC}{RC}{RC}
        {RC}{RC}{RC}
        {R}{R}{R}
\TikZRubikFaceTop
        {YC}{YC}{YC}
        {YC}{YC}{YC}
        {YC}{YC}{YC}
\BuildArray

\begin{tikzpicture}[scale=0.5]
 \clip (-3,-2.5) rectangle (3,2.5);
 \begin{scope}[tdplot_main_coords]
  \filldraw [canvas is yz plane at x=1.5] (-1.5,-1.5) rectangle (1.5,1.5);
  \filldraw [canvas is xz plane at y=1.5] (-1.5,-1.5) rectangle (1.5,1.5);
  \filldraw [canvas is yx plane at z=1.5] (-1.5,-1.5) rectangle (1.5,1.5);
  \foreach \X [count=\XX starting from 0] in {-1.5,-0.5,0.5}{
   \foreach \Y [count=\YY starting from 0] in {-1.5,-0.5,0.5}{
   \pgfmathtruncatemacro{\Z}{\XX+3*(2-\YY)}
   \pgfmathsetmacro{\mycolor}{\myarray[\Z]}
    \draw [thick,canvas is yz plane at x=1.5,shift={(\X,\Y)},fill=\mycolor] (0.5,0) -- ({1-\radius},0) arc (-90:0:\radius) -- (1,{1-\radius}) arc (0:90:\radius) -- (\radius,1) arc (90:180:\radius) -- (0,\radius) arc (180:270:\radius) -- cycle;
    \ifshowcellnumber
     \node[canvas is yz plane at x=1.5,shift={(\X+0.5,\Y+0.5)}] {\Z};
    \fi 
    \pgfmathtruncatemacro{\Z}{2-\XX+3*(2-\YY)+9}
    \pgfmathsetmacro{\mycolor}{\myarray[\Z]}
    \draw [thick,canvas is xz plane at y=1.5,shift={(\X,\Y)},fill=\mycolor] (0.5,0) -- ({1-\radius},0) arc (-90:0:\radius) -- (1,{1-\radius}) arc (0:90:\radius) -- (\radius,1) arc (90:180:\radius) -- (0,\radius) arc (180:270:\radius) -- cycle;
    \ifshowcellnumber
     \node[canvas is xz plane at y=1.5,shift={(\X+0.5,\Y+0.5)},xscale=-1] {\Z};
    \fi 
    \pgfmathtruncatemacro{\Z}{2-\YY+3*\XX+18}
    \pgfmathsetmacro{\mycolor}{\myarray[\Z]}
    \draw [thick,canvas is yx plane at z=1.5,shift={(\X,\Y)},fill=\mycolor] (0.5,0) -- ({1-\radius},0) arc (-90:0:\radius) -- (1,{1-\radius}) arc (0:90:\radius) -- (\radius,1) arc (90:180:\radius) -- (0,\radius) arc (180:270:\radius) -- cycle;
    \ifshowcellnumber
     \node[canvas is yx plane at z=1.5,shift={(\X+0.5,\Y+0.5)},xscale=-1,rotate=-90] {\Z};
    \fi 
    }
   }
 \end{scope}
\end{tikzpicture}   

\end{minipage}%
&
=\hspace{-1cm}&
\begin{minipage}{0.2\linewidth}
\TikZRubikFaceLeft
        {B}{B}{B}
        {B}{B}{B}
        {B}{B}{B}
\TikZRubikFaceRight
        {R}{R}{R}
        {R}{R}{R}
        {R}{R}{R}
\TikZRubikFaceTop
        {Y}{Y}{Y}
        {Y}{Y}{Y}
        {Y}{Y}{Y}
\BuildArray

\begin{tikzpicture}[scale=0.5]
 \clip (-3,-2.5) rectangle (3,2.5);
 \begin{scope}[tdplot_main_coords]
  \filldraw [canvas is yz plane at x=1.5] (-1.5,-1.5) rectangle (1.5,1.5);
  \filldraw [canvas is xz plane at y=1.5] (-1.5,-1.5) rectangle (1.5,1.5);
  \filldraw [canvas is yx plane at z=1.5] (-1.5,-1.5) rectangle (1.5,1.5);
  \foreach \X [count=\XX starting from 0] in {-1.5,-0.5,0.5}{
   \foreach \Y [count=\YY starting from 0] in {-1.5,-0.5,0.5}{
   \pgfmathtruncatemacro{\Z}{\XX+3*(2-\YY)}
   \pgfmathsetmacro{\mycolor}{\myarray[\Z]}
    \draw [thick,canvas is yz plane at x=1.5,shift={(\X,\Y)},fill=\mycolor] (0.5,0) -- ({1-\radius},0) arc (-90:0:\radius) -- (1,{1-\radius}) arc (0:90:\radius) -- (\radius,1) arc (90:180:\radius) -- (0,\radius) arc (180:270:\radius) -- cycle;
    \ifshowcellnumber
     \node[canvas is yz plane at x=1.5,shift={(\X+0.5,\Y+0.5)}] {\Z};
    \fi 
    \pgfmathtruncatemacro{\Z}{2-\XX+3*(2-\YY)+9}
    \pgfmathsetmacro{\mycolor}{\myarray[\Z]}
    \draw [thick,canvas is xz plane at y=1.5,shift={(\X,\Y)},fill=\mycolor] (0.5,0) -- ({1-\radius},0) arc (-90:0:\radius) -- (1,{1-\radius}) arc (0:90:\radius) -- (\radius,1) arc (90:180:\radius) -- (0,\radius) arc (180:270:\radius) -- cycle;
    \ifshowcellnumber
     \node[canvas is xz plane at y=1.5,shift={(\X+0.5,\Y+0.5)},xscale=-1] {\Z};
    \fi 
    \pgfmathtruncatemacro{\Z}{2-\YY+3*\XX+18}
    \pgfmathsetmacro{\mycolor}{\myarray[\Z]}
    \draw [thick,canvas is yx plane at z=1.5,shift={(\X,\Y)},fill=\mycolor] (0.5,0) -- ({1-\radius},0) arc (-90:0:\radius) -- (1,{1-\radius}) arc (0:90:\radius) -- (\radius,1) arc (90:180:\radius) -- (0,\radius) arc (180:270:\radius) -- cycle;
    \ifshowcellnumber
     \node[canvas is yx plane at z=1.5,shift={(\X+0.5,\Y+0.5)},xscale=-1,rotate=-90] {\Z};
    \fi 
    }
   }
 \end{scope}
\end{tikzpicture}   

\end{minipage}
\end{tabular}
\end{example}

Now, our purpose is to show that the multiplication is an associative binary multiplication. From now and throughout the text, everywhere will be need, $i_d=j_1$ \textbf{omitting the delta Kronecker symbol} for any product of two hypermatrices, unless it will be absolutely necessary. 

\begin{teo}
\label{Asso}
Let $A\in\f^{m_1\times m_2\times \dots\times m_d},\ B\in\f^{m_d\times m_2\times \dots\times m_{d-1}\times n_d}$ and $C\in\f^{n_d\times m_2\times \dots\times m_{d-1}\times r_d}$ hypermatrices of order $d$. Then 
\[
(AB)C=A(BC).
\]
\end{teo}

\begin{proof}
Note that it is enough to prove for the elements of the natural basis. For an arbitrary element, the associativity is a consequence of the bilinearity of the product. Let $E_{x_1,x_2,\dots,x_d}\in\f^{m_1\times m_2\times \dots\times m_d},\ E_{y_1,y_2,\dots,y_d}\in\f^{m_d\times m_2\times \dots\times n_d}$ and $E_{z_1,z_2,\dots,z_d}\in\f^{n_d\times m_2\times \dots\times r_d}$ with $x_d=y_1$ and $y_d=z_1$. Then,
\begin{align*}
(E_{x_1,x_2,\dots,x_d}E_{x_d,y_2,\dots,y_d})E_{z_1,z_2,\dots,z_d}
&=\sum_{1\leq r<d}E_{x_1,x_2,\dots,x_r,y_{r+1},\dots,y_d}E_{z_1,z_2,\dots,z_d}\\
&\quad-\sum_{1\leq r<d-1}E_{x_1,x_2,\dots,x_r,y_{1},y_{r+2},\dots,y_d}E_{z_1,z_2,\dots,z_d}.
\end{align*}
Note that for any $1\leq r<d$, we have
\begin{align*}
E_{x_1,\dots,x_r,y_{r+1},\dots,y_d}E_{z_1,\dots,z_d}
&=\sum_{1\leq l\leq r<d}E_{x_1,\dots,x_l,z_{l+1},\dots,z_d}+\sum_{r+l<d}E_{x_1,\dots,x_r,y_{r+1},\dots,y_{r+l},z_{r+l+1},\dots,z_d}\\
&-\sum_{1\leq l\leq r<d-1}{\scriptstyle E_{x_1,\dots,x_l,z_{1},z_{l+2}\dots,z_d}}-\sum_{ r+l+1<d} \scriptstyle E_{x_1,\dots,x_r,y_{r+1},\dots,y_{r+l},z_1,z_{r+l+2},\dots,z_d}.
\end{align*}
Furthermore, for any $r<d-1$ holds
\begin{align*}
E_{x_1,\dots,x_r,y_{1},y_{r+2},\dots,y_d}E_{z_1,\dots,z_d}
&=\sum_{1\leq l\leq r<d-1}E_{x_1,\dots,x_l,z_{l+1},\dots,z_d}+E_{x_1,\dots,x_r,y_{1},z_{r+2},\dots,z_d}\\
&+\sum_{r+l<d}{\scriptstyle E_{x_1,\dots,x_r,y_{1},y_{r+2}\dots,y_{r+l},z_{r+l+1},\dots,z_d}}-\sum_{1\leq l\leq r<d-1}\scriptstyle E_{x_1,\dots,x_l,z_{1},z_{l+2}\dots,z_d}\\
&-E_{x_1,\dots,x_r,y_{1},z_1,z_{r+3},\dots,z_d}-\sum_{ r+l+1<d}\scriptstyle E_{x_1,\dots,x_r,y_{1},y_{r+2}\dots,y_{r+l},z_1,z_{r+l+2},\dots,z_d}.
\end{align*}
Thus,
\begin{align*}
(E_{x_1,x_2,\dots,x_d}E_{x_d,y_2,\dots,y_d})E_{y_d,z_2,\dots,z_d}
&= \sum_{1\leq r<d}E_{x_1,\dots,x_r,z_{r+1},\dots,z_d}-\sum_{ r+1<d}E_{x_1,\dots,x_r,z_{1},z_{r+2},\dots,z_d}\\
&\quad+\sum_{\substack {1< r+l<d\\r\geq1}}E_{x_1,\dots,x_r,y_{r+1},\dots,y_{r+l},z_{r+l+1},\dots,z_d}\\
&\quad-\sum_{\substack {1< r+l<d-1\\ r\geq1}}E_{x_1,\dots,x_r,y_{r+1},\dots,y_{r+l},z_1,z_{r+l+2},\dots,z_d}\\
&\quad-\sum_{1\leq r<d-1}E_{x_1,\dots,x_r,y_{1},z_{r+2},\dots,z_d}\\
&\quad-\sum_{\substack {2< r+l<d-1	\\r\geq1}}E_{x_1,\dots,x_r,y_{1},y_{r+2}\dots,y_{r+l},z_{r+l+1},\dots,z_d}\\
&\quad+\sum_{r<d-2}E_{x_1,\dots,x_r,y_{1},z_1,z_{r+3},\dots,z_d}\\
&\quad+\sum_{\substack {2< r+l<d-1\\ r\geq1}}E_{x_1,\dots,x_r,y_{1},y_{r+2}\dots,y_{r+l},z_1,z_{r+l+2},\dots,z_d}.
\end{align*}
On the other hand,
\begin{align*}
E_{x_1,x_2,\dots,x_d}(E_{x_d,y_2,\dots,y_d}E_{y_d,z_2,\dots,z_d})
&=\sum_{1\leq r<d}E_{x_1,\dots,x_d}E_{y_1,\dots,y_l,z_{l+1},\dots,z_d}\\
&\quad-\sum_{1\leq r<d-1}E_{x_1,\dots,x_d}E_{y_1,\dots,y_r,z_1,z_{r+2},\dots,z_d}.
\end{align*}
For a given $1\leq l<d$ we have
\begin{align*}
E_{x_1,\dots,x_d}E_{y_1,\dots,y_l,z_{l+1},\dots,z_d}&
= \sum_{l\leq r<d}E_{x_1,\dots,x_r,z_{r+1},\dots,z_d}+\sum_{r<l<d}E_{x_1,\dots,x_r,y_{r+1},\dots,y_l,z_{l+1},\dots,z_d}\\
&\quad-\sum_{l-1\leq r<d-1}E_{x_1,\dots,x_r,y_{1},z_{r+2},\dots,z_d}\\
&\quad-\sum_{r<l-1<d-1}E_{x_1,\dots,x_r,y_{1},y_{r+2}\dots,y_l,z_{l+1},\dots,z_d}.
\end{align*}
Moreover, for $l<d-1$, we have
\begin{align*}
E_{x_1,\dots,x_d}E_{y_1,\dots,y_l,z_1,z_{l+2},\dots,z_d}
&=\sum_{l+1\leq r<d}E_{x_1,\dots,x_r,z_{r+1},\dots,z_d}+E_{x_1,\dots,x_l,z_1,z_{l+2},\dots,z_d}\\
&+\sum_{r<l}E_{x_1,\dots,x_r,y_{r+1},\dots,y_l,z_1,z_{l+2},\dots,z_d}-\sum_{\substack {l\leq r\\ r+1<d}}E_{x_1,\dots,x_r,y_1,z_{r+2},\dots,z_d}\\
&-E_{x_1,\dots,x_{l-1},y_1,z_1,z_{l+2},\dots,z_d}-\sum_{r<l}E_{x_1,\dots,x_{r},y_1,y_{r+2},\dots,y_l,z_1,z_{l+2},\dots,z_d}.
\end{align*}
Thus,
\begin{align*}
E_{x_1,x_2,\dots,x_d}(E_{x_d,y_2,\dots,y_d}E_{y_d,z_2,\dots,z_d})&= \sum_{l<d}E_{x_1,\dots,x_l,z_{l+1},\dots,z_d}-\sum_{l< d-1}E_{x_1,\dots,x_l,y_{1},z_{l+2},\dots,z_d}\\
&+\sum_{r<l<d}E_{x_1,\dots,x_r,y_{r+1},\dots,y_l,z_{l+1},\dots,z_d}\\
&-\sum_{\substack {l< d\\r<l-1}}E_{x_1,\dots,x_r,y_{1},y_{r+2}\dots,y_l,z_{l+1},\dots,z_d}\\
&-\sum_{l+1<d}E_{x_1,\dots,x_l,z_1,z_{l+2},\dots,z_d}\\
&-\sum_{r<l<d-1}E_{x_1,\dots,x_r,y_{r+1},\dots,y_l,z_1,z_{l+2},\dots,z_d}\\
&+\sum_{l<d-1}E_{x_1,\dots,x_{l-1},y_1,z_1,z_{l+2},\dots,z_d}\\
&+\sum_{r<l<d}E_{x_1,\dots,x_{r},y_1,y_{r+2},\dots,y_l,z_1,z_{l+2},\dots,z_d}.
\end{align*}
This conclude the proof of the theorem.
\end{proof}

\section{The algebras of hypermatrices}
\label{Sec4}

If we compare with matrices, it is only one way to define algebra of matrices. However, in this case, there are many other ways to define algebras of hypermatrices. We will introduce the general case and we will analyze in a deeper way the cubic hypermatrix algebra, which result as a particular case. Firstly, consider $m\leq n_s$ for any $2\leq s\leq d$, and $\f^{m\times n_2\dots\times n_{d-1}\times m}$. As a consequence of the before section, we have:

\begin{prop}
If $m\leq n_s$ for any $2\leq s\leq d-1$, then $\f^{m\times n_2\dots\times n_{d-1}\times m}$ is an associative algebra.
\end{prop} 

\begin{proof}
From Definition~\ref{HProd}, if $A,B\in\f^{m\times n_2\dots\times n_{d-1}\times m}$, we obtain $AB\in\f^{m\times n_2\dots\times n_{d-1}\times m}$. Associativity is given by Theorem~\ref{Asso}.
\end{proof}

In the above algebra, the $T$-transpose operation could be not defined. Thus, we consider a particular case:

\begin{prop}
Let  $m_1\leq m_s$ for any $s< d$, and suppose that $m_{j}=m_{d+1-j}$ for any $j\leq d$. Then $\f^{m_1\times m_2\dots\times m_{d-1}\times m_d}$ is an associative algebra such that $T$-transpose operation is well-defined.
\end{prop} 

\begin{proof}
It is clear since, $A^T\in\f^{m_1\times m_2\dots\times m_{d-1}\times m_d}$.
\end{proof}

Recall that whether $m_i=m_j$ for any $i,j\leq d$, we have the cubical hypermatrices and we have denoted by $\f^{\overrightarrow{m}}$.

\begin{prop}
Let $\f^{\overrightarrow{m}}$ be the cubical hypermatrices of dimension $m$ and order $d$. Definition~\ref{HProd} turns $\f^{\overrightarrow{m}}$ an associative $\f$-algebra with unity and unique transpose operation.
\end{prop}

\begin{proof}
Note that for any $i_1,\dots,i_d$, and $s\leq m$ holds:
\begin{align*}
E_{s,s,\dots,s}E_{i_1,\dots,i_d}&=\delta_{s,i_1}\big(\sum_{2\leq r\leq d}E_{s,\dots,s,i_{r},\dots,i_{d}}\\
&\quad-\sum_{3\leq r\leq d}E_{s,\dots,s,i_{r},\dots,i_{d}}\big)\\
&=\delta_{s,i_1}E_{i_1,\dots,i_d}.
\end{align*}
In a similar way, we have 
\[
E_{i_1,\dots,i_d}E_{s,\dots,s}=\delta_{i_d,s}E_{i_1,\dots,i_d}.
\] 
Thus, the unity of this associative algebra is 
\[
\mathfrak I^d_m=\sum_{i\leq m}E_{s},
\]
where $E_{s}=E_{s,s,\dots,s}$.
\end{proof}

The cubical hypermatrix algebra of dimension $m$ and order $d$ will be denoted by $\mathfrak h^dM(m,\f)$. Since the algebra has a unity element and a unique transpose element, the concepts as invertible, orthogonal, involutive, and other ones, are the same as that for the algebra of matrices.

\section{The structure of the cubic algebra }
\label{Sec5}

In this section we will study the associative algebra of hypermatrices $\mathfrak h^dM(m,\f)$ of order $d$ and dimension $m$. Particularly, we define the upper and lower hypermatrix subalgebra and other ones. The first thing we note is that in general, $\mathfrak h^dM(m,\f)$ is not a simple algebra. 

\begin{prop}
$\mathfrak h^dM(m,\f)$ is simple if and only if, for every non zero ideal $I$, there exists $E_{i_1,i_2,\dots,i_d}\in I$.
\end{prop}

\begin{proof}
If $\mathfrak h^dgl(n,\f)$ is simple, the only non zero ideal is itself, and the condition holds. Now, suppose that for every non zero ideal $I$, there exists $E_{i_1,i_2,\dots,i_d}\in I$. We use induction to proof that for $s< d$ and any $j_1,j_2,\dots, j_s$, $E_{j_1,\dots,j_s,i_{s+1},\dots,i_d}\in I$. Since $E_{i_1,i_2,\dots,i_d}\in I$, multiplying at left by $E_{j_1,i_1,\dots,i_1}$ we obtain
\begin{align*}
E_{j_1,i_1,\dots,i_1}E_{i_1,i_2,\dots,i_d}&=\sum_{s<d}E_{j_1,i_1,\dots,i_1,i_{s+1},\dots,i_d}-\sum_{s<d-1}E_{j_1,i_1,\dots,i_1,i_{s+2},\dots,i_d}\\
&=E_{j_1,i_2,\dots,i_d}.
\end{align*}
Thus, the property holds for $s=1$. Suppose that $E_{j_1,\dots,j_t,i_{t+1},\dots,i_d}\in I$ for any $j_s\leq m$. So, consider $E_{i_{t+1},\dots,i_{t+1},i_{t+1},i_{t+2},\dots,i_d}\in I$, and multiply by $E_{j_1,\dots,j_t,i_{t+1},\dots,i_{t+1}}$:
\begin{align*}
E_{j_1,j_2,\dots,j_t,j_{t+1},i_{t+1},\dots,i_{t+1}}E_{i_{t+1},\dots,i_{t+1},i_{t+2},\dots,i_d}&=\sum_{t+1\leq s<d}E_{j_1,\dots,j_{t+1},i_{t+1},\dots,i_{t+1},i_{s+1},\dots,i_d}\\
&\quad+\sum_{s\leq t}E_{j_1,\dots,j_{s},i_{t+1},\dots,i_{t+1},i_{t+2},\dots,i_d}\\
&\quad -\sum_{t+1\leq s<d-1}E_{j_1,\dots,j_{t+1},i_{t+1},\dots,i_{t+1},i_{s+2},\dots,i_d}\\
&\quad-\sum_{s\leq t}E_{j_1,\dots,j_{s},i_{t+1},\dots,i_{t+1},i_{t+2},\dots,i_d}\\
&=E_{j_1,j_2,\dots,j_t,j_{t+1},i_{t+2},\dots,i_{d}}.
\end{align*}
It means that $E_{j_1,j_2,\dots,j_{d-1},i_{d}}\in I$ for any $j_s\leq m$. Note that
\[
E_{j_1,j_2,\dots,j_{d-1},i_{d}}E_{i_d,\dots,i_{d},j_{d}}=E_{j_1,j_2,\dots,j_{d-1},j_{d}}.
\]
Therefore, $I=\mathfrak h^dM(m,\f)$.
\end{proof}

The latter proposition allows us to describe the reason that the property of simplicity is lost in $\mathfrak h^dM(m,\f)$. 

\begin{example}
Consider $\mathfrak h^3M(2,\f)$ and
\[
I=\vspan\{E_{1,2,2}-E_{1,1,2},E_{2,2,2}-E_{2,1,2},E_{1,2,1}-E_{1,1,1},E_{2,2,1}-E_{2,1,1}\}.
\]
Note that $E_{i,j,j}E_{j,k,r}=E_{i,k,s}E_{s,s,r}=E_{i,k,r}$. Since
\begin{align*}
E_{1,1,2}I&=\{E_{1,2,2}-E_{1,1,2},E_{1,2,1}-E_{1,1,1}\},\\
E_{2,2,1}I&=\{E_{2,2,2}-E_{2,1,2},E_{2,2,1}-E_{2,1,1}\},\\
E_{1,2,1}I&=\{E_{1,2,2}-E_{1,1,2},E_{1,2,1}-E_{1,1,1}\},\\
E_{2,1,2}I&=\{E_{2,2,2}-E_{2,1,2},E_{2,2,1}-E_{2,1,1}\},\\
IE_{1,2,2}&=\{E_{1,2,2}-E_{1,1,2},E_{2,2,1}-E_{2,1,1}\},\\
IE_{2,1,1}&=\{E_{1,2,1}-E_{1,1,1},E_{2,2,1}-E_{2,1,1}\},\\
IE_{1,2,1}&=\{E_{1,2,1}-E_{1,1,1},E_{2,2,1}-E_{2,1,1}\},\\
IE_{2,1,2}&=\{E_{1,2,2}-E_{1,1,2},E_{2,2,2}-E_{2,1,2}\},
\end{align*}
we conclude that $I$ is an ideal of $\mathfrak h^3M(2,\f)$. Therefore, it is not simple.
\end{example}

In the general case, we have:

\begin{prop}
The algebra $\mathfrak h^dM(m,\f)$ is not simple.
\end{prop}

\begin{proof}
Fixing $1<s<d$, and $1\leq l\neq r\leq m$, denote 
\[
I(s,l,r)=\vspan\{E_{x_1,x_2,\dots,x_{s-1},l,x_{s+1},\dots,x_d}-E_{x_1,x_2,\dots,x_{s-1},r,x_{s+1},\dots,x_d}\}.
\]
We will verify that $I(s,l,r)$ is a proper ideal of $\mathfrak h^dM(m,\f)$. Set $E=E_{x_1,x_2,\dots,x_{s-1},l,x_{s+1},\dots,x_d}-E_{x_1,x_2,\dots,x_{s-1},r,x_{s+1},\dots,x_d}$. For any $E_{z_1,z_2,\dots,z_d}\in\mathfrak h^dM(m,\f)$,
\begin{align*}
E_{z_1,z_2,\dots,z_d}E&=\sum_{s\leq t<d}E_{z_1,z_2,\dots,z_{t},x_{t+1},\dots,x_d}-E_{z_1,z_2,\dots,z_{t},x_{t+1},\dots,x_d}\\
&+E_{z_1,z_2,\dots,z_{s-1},l,x_{s+1},\dots,x_d}-E_{z_1,z_2,\dots,z_{s-1},r,x_{s+1},\dots,x_d}\\
&+\sum_{t<s}E_{z_1,z_2,\dots,z_{t},x_{t+1},\dots,x_{s-1},l,x_{s+1},\dots,x_d}-E_{z_1,z_2,\dots,z_{t},x_{t+1},\dots,x_{s-1},r,x_{s+1},\dots,x_d}\\
&-\sum_{s-1\leq t<d-1}E_{z_1,z_2,\dots,z_{t},x_{1},x_{t+2},\dots,x_d}-E_{z_1,z_2,\dots,z_{t},x_1,x_{t+2},\dots,x_d}\\
&-\sum_{t<s-1}E_{z_1,z_2,\dots,z_{t},x_1,x_{t+2},\dots,x_{s-1},l,x_{s+1},\dots,x_d}-E_{z_1,z_2,\dots,z_{t},x_1,x_{t+2},\dots,x_{s-1},r,x_{s+1},\dots,x_d}\\
&=E_{z_1,z_2,\dots,z_{s-1},l,x_{s+1},\dots,x_d}-E_{z_1,z_2,\dots,z_{s-1},r,x_{s+1},\dots,x_d}\\
&+\sum_{t<s}E_{z_1,z_2,\dots,z_{t},x_{t+1},\dots,x_{s-1},l,x_{s+1},\dots,x_d}-E_{z_1,z_2,\dots,z_{t},x_{t+1},\dots,x_{s-1},r,x_{s+1},\dots,x_d}\\
&-\sum_{t<s-1}E_{z_1,z_2,\dots,z_{t},x_1,x_{t+2},\dots,x_{s-1},l,x_{s+1},\dots,x_d}-E_{z_1,z_2,\dots,z_{t},x_1,x_{t+2},\dots,x_{s-1},r,x_{s+1},\dots,x_d}\\
&\quad\in I(s,l,r).
\end{align*}
On the other hand,
\begin{align*}
EE_{z_1,z_2,\dots,z_d}&=\sum_{s+1\leq t<d}E_{x_1,\dots,x_{s-1},l,x_{s+1},\dots,x_t,z_{t+1},\dots,z_d}-E_{x_1,\dots,x_{s-1},r,x_{s+1},\dots,x_t,z_{t+1},\dots,z_d}\\
&+E_{x_1,\dots,x_{s-1},l,z_{s+1},\dots,z_d}-E_{x_1,\dots,x_{s-1},r,z_{s+1},\dots,z_d}\\
&+\sum_{t<s}E_{x_1,\dots,x_t,z_{t+1},\dots,z_d}-E_{x_1,\dots,x_t,z_{t+1},\dots,z_d}\\
&-\sum_{s+1\leq t<d-1}E_{x_1,\dots,x_{s-1},l,x_{s+1},\dots,x_t,z_1,z_{t+2},\dots,z_d}-E_{x_1,\dots,x_{s-1},r,x_{s+1},\dots,x_t,z_1,z_{t+2},\dots,z_d}\\
&-E_{x_1,\dots,x_{s-1},l,z_1,z_{s+2},\dots,z_d}-E_{x_1,\dots,x_{s-1},r,z_1,z_{s+2},\dots,z_d}\\
&-\sum_{t<s}E_{x_1,\dots,x_t,z_1,z_{t+2},\dots,z_d}-E_{x_1,\dots,x_t,z_1,z_{t+2},\dots,z_d}\\
&=\sum_{s+1\leq t<d}E_{x_1,\dots,x_{s-1},l,x_{s+1},\dots,x_t,z_{t+1},\dots,z_d}-E_{x_1,\dots,x_{s-1},r,x_{s+1},\dots,x_t,z_{t+1},\dots,z_d}\\
&+E_{x_1,\dots,x_{s-1},l,z_{s+1},\dots,z_d}-E_{x_1,\dots,x_{s-1},r,z_{s+1},\dots,z_d}\\
&-\sum_{s+1\leq t<d-1}E_{x_1,\dots,x_{s-1},l,x_{s+1},\dots,x_t,z_1,z_{t+2},\dots,z_d}-\scriptstyle E_{x_1,\dots,x_{s-1},r,x_{s+1},\dots,x_t,z_1,z_{t+2},\dots,z_d}\\
&-E_{x_1,\dots,x_{s-1},l,z_1,z_{s+2},\dots,z_d}-E_{x_1,\dots,x_{s-1},r,z_1,z_{s+2},\dots,z_d}\in I(s,l,r).
\end{align*}
\end{proof}

\begin{defin}
Denote by $\mathfrak D^d_m$ the vector space spanned by $E_s$ for any $s\leq d$. We call $\mathfrak D^d_m$ the diagonal hypermatrices subspace.
\end{defin}

\begin{prop}
$\mathfrak D^d_m$ is a unitary subalgebra of $\mathfrak h^dM(m,\f)$.
\end{prop}

\begin{proof}
Let $A,B\in \mathfrak D^d_m$ and consider $(i_1,i_2,\dots,i_d)$ such that $i_r\neq i_{r+1}$. Thus,
\begin{align*}
(AB)_{i_1,i_2,\dots,i_d}&=\sum_{s<d}a_{i_1,\dots,i_s,j_{s+1},\dots, j_d}b_{j_1,\dots,j_s,i_{s+1},\dots, i_d}\\
&\quad-\sum_{s<d}a_{i_1,\dots,i_{s-1},j_{s},\dots, j_{d-1},i_{s}}b_{i_{s},k_2,\dots,k_{s},i_{s+1},\dots, i_d}.
\end{align*}
If $r< s$, then $a_{i_1,\dots,i_s,j_{s+1},\dots, j_d}=a_{i_1,\dots,i_{s-1,}j_{s},\dots, j_{d-1},i_{s}}=0$. When $r>s$, we obtain $b_{j_1,\dots,j_s,i_{s+1},\dots, i_d}=b_{i_{s},k_2,\dots,k_{s},i_{s+1},\dots, i_d}=0$. For $r=s$, we have $b_{i_{s},k_2,\dots,k_{s},i_{s+1},\dots, i_d}=0$ and $a_{i_1,\dots,i_s,j_{s+1},\dots, j_d}b_{j_1,\dots,j_s,i_{s+1},\dots, i_d}\neq0$ implies that $i_r=j_d=j_1=i_{r+1}$. Therefore, $AB\in \mathfrak D^d_m$.
\end{proof}

\begin{defin}
Let $\mathfrak{Uh}^d(m,\f)$ the vector space spanned by $E_{i_1,i_2,\dots,i_d}$ such that $i_s\leq i_{s+1}$ for any $s< d$. We call $\mathfrak {Uh}^d(m,\f)$ the upper triangular hypermatrix subspace.
\end{defin}

\begin{defin}
The vector space spanned by $E_{i_1,i_2,\dots,i_d}$ such that $i_s\geq i_{s+1}$ for any $s< d$, denoted by $\mathfrak {Lh}^d(m,\f)$ is called the lower triangular hypermatrix subspace.
\end{defin}

\begin{prop}
$\mathfrak {Uh}^d(m,\f)$ is a unitary subalgebra of $\mathfrak h^dM(m,\f)$.
\end{prop}

\begin{proof}
Recall that the unity belong to $\mathfrak {Uh}^d(m,\f)$. Consider $A,\ B\in\mathfrak {Uh}^d(m,\f)$ and let $(i_1,i_2,\dots,i_d)$ such that $r$ is the first integer such that $i_r>i_{r+1}$. Thus,
\begin{align*}
(AB)_{i_1,i_2,\dots,i_d}&=\sum_{s<d}a_{i_1,\dots,i_s,j_{s+1},\dots,j_d}b_{j_1,\dots,j_s,i_{s+1},\dots,i_d}\\
&\quad-\sum_{s<d-1}a_{i_1,\dots,i_s,j_{s+1},\dots,j_{d-1},i_{s+1}}b_{i_{s+1},k_2,\dots,k_{s+1},i_{s+2},\dots,i_d}.
\end{align*}
Note that for $r<s$ we have $a_{i_1,\dots,i_s,j_{s+1},\dots,j_d}=a_{i_1,\dots,i_s,j_{s+1},\dots,j_{d-1},i_{s+1}}=0$, and for $r>s$ then $b_{j_1,\dots,j_s,i_{s+1},\dots,i_d}=b_{i_{s+1},k_2,\dots,k_{s+1},i_{s+2},\dots,i_d}=0$. Furthermore, ${\scriptstyle a_{i_1,\dots,i_r,j_{s+1},\dots,j_{d-1},i_{r+1}}}$$=a_{i_1,\dots,i_r,j_{r+1},\dots,j_d}b_{j_1,\dots,j_r,i_{r+1},\dots,i_d}=0$. Otherwise, $i_r\leq j_d=j_1\leq i_{r+1}$. Thus, 
\[
(AB)_{i_1,i_2,\dots,i_d}=0
\]
and $AB\in\mathfrak {Uh}^d(m,\f)$.
\end{proof}

An analogous argue shows that:

\begin{prop}
$\mathfrak {Lh}^d(m,\f)$ is a unitary subalgebra of $\mathfrak h^dM(m,\f)$.
\end{prop}

Similar for matrices, we can embedding $\mathfrak h^{d}M(m-1,\f)\subset \mathfrak h^d M(m,\f)$. Indeed, consider 
\[
\iota:\mathfrak h^{d}M(m-1,\f)\rightarrow \mathfrak h^d M(m,\f)
\]
where
\[
\iota(A)_{i_1,i_2,\dots,i_d}=
\begin{cases}
a_{i_1,i_2,\dots,i_d},&\text{if }i_s<m\text{ for all }s,\\
0,&\text{otherwise}.
\end{cases}
\]

\begin{prop}
Let $\iota$ the map defined bellow. Then $\iota$ is an injective algebra homomorphism.
\end{prop}

\begin{proof}
Consider $A,\ B\in\mathfrak h^{d}M(m-1,\f)$. Firstly, note that
\begin{align*}
(\iota(A)\iota(B))_{i_1,i_2,\dots,i_d}&=\sum_{\substack {s<d\\j_r\leq n}}\iota(A)_{i_1,\dots,i_s,j_{s+1},\dots,j_d}\iota(B)_{j_1,\dots,j_s,i_{s+1},\dots,i_d}\\
&\quad-\sum_{\substack {s<d-1\\j_r\leq n}}\iota(A)_{i_1,\dots,i_s,j_{s+1},\dots,j_{d-1},i_{s+1}}\iota(B)_{i_{s+1},k_2\dots,k_{s+1},i_{s+2},\dots,i_d}\\
&=\sum_{\substack {s<d\\j_r\leq n-1}}\iota(A)_{i_1,\dots,i_s,j_{s+1},\dots,j_d}\iota(B)_{j_1,\dots,j_s,i_{s+1},\dots,i_d}\\
&\quad-\sum_{\substack {s<d-1\\j_r\leq n-1}}\iota(A)_{i_1,\dots,i_s,j_{s+1},\dots,j_{d-1},i_{s+1}}\iota(B)_{i_{s+1},k_2\dots,k_{s+1},i_{s+2},\dots,i_d}.
\end{align*}
If there exists some $r$ such that $i_r=m$, then $(\iota(A)\iota(B))_{i_1,i_2,\dots,i_d}=0$. Otherwise, 
\[
(\iota(A)\iota(B))_{i_1,i_2,\dots,i_d}=\iota(AB)_{i_1,i_2,\dots,i_d}.
\]
\end{proof}

An interesting property that we can show is that hypermatrices of order $d$ and dimension $m$ are a subalgebra of the hypermatrices of order $d+1$ and the same dimension. In fact, consider 
\[
\nu :\mathfrak h^{d}M(m,\f)\rightarrow \mathfrak h^{d+1}M(m,\f)
\]
such that 
\[
\nu(A)_{i_1,i_2,\dots,i_d,i_{d+1}}=
\begin{cases}
a_{i_1,i_2,\dots,i_d}&\text{ if }i_{d+1}=i_d,\\
0&\text{otherwise}.
\end{cases}
\]

\begin{prop}
The map $\nu$ is an injective algebra homomorphism.
\end{prop}

\begin{proof}
We will verify it for the elements of the standard basis. Let $E_{i_1,\dots,i_d},\ E_{j_1,\dots,j_d}\in\mathfrak h^{d}M(m,\f)$. Recall that $\nu(E_{i_1,\dots,i_d})=E_{i_1,\dots,i_d,i_d}$, thus
\begin{align*}
E_{i_1,\dots,i_d,i_d}E_{j_1,\dots,j_d,j_d}&=E_{i_1,\dots,i_d,j_d}+\sum_{s<d}E_{i_1,\dots,i_s,j_{s+1},\dots,j_d,j_d}\\
&\quad-E_{i_1,\dots,i_d,j_d}-\sum_{s<d-1}E_{i_1,\dots,i_s,j_{s+1},\dots,j_d,j_d}\\
&=\sum_{s<d}\nu(E_{i_1,\dots,i_s,j_{s+1},\dots,j_d})-\sum_{s<d-1}\nu(E_{i_1,\dots,i_s,j_{s+1},\dots,j_d})\\
&=\nu\bigg(\sum_{s<d}E_{i_1,\dots,i_s,j_{s+1},\dots,j_d}-\sum_{s<d-1}E_{i_1,\dots,i_s,j_{s+1},\dots,j_d})\bigg)\\
&=\nu(E_{i_1,\dots,i_d}E_{j_1,\dots,j_d}).
\end{align*}
\end{proof}

The above results indicates that we have the following chain of subalgebras:
\[
\mathfrak h^{d-1}M(m,\f)\subset \mathfrak h^d M(m,\f)\subset \mathfrak h^dM(m+1,\f).
\]
Thus, we have the next diagramm:
\[
\xymatrix{
&\ar@{^{(}->}[d]&\ar@{^{(}->}[d]&\ar@{^{(}->}[d]&\\
\ar@{^{(}->}[r]&\mathfrak h^{d-1}M(m-1,\f)\ar@{^{(}->}[r]\ar@{^{(}->}[d]&\mathfrak h^{d}M(m-1,\f)\ar@{^{(}->}[d]\ar@{^{(}->}[r]&\mathfrak h^{d+1}M(m-1,\f)\ar@{^{(}->}[d]\ar@{^{(}->}[r]&\\
\ar@{^{(}->}[r]&\mathfrak h^{d-1}M(m,\f)\ar@{^{(}->}[r]\ar@{^{(}->}[d]&\mathfrak h^{d}M(m,\f)\ar@{^{(}->}[d]\ar@{^{(}->}[r]&\mathfrak h^{d+1}M(m,\f)\ar@{^{(}->}[d]\ar@{^{(}->}[r]&\\
\ar@{^{(}->}[r]&\mathfrak h^{d-1}M(m+1,\f)\ar@{^{(}->}[r]\ar@{^{(}->}[d]&\mathfrak h^{d}M(m+1,\f)\ar@{^{(}->}[d]\ar@{^{(}->}[r]&\mathfrak h^{d+1}M(m+1,\f)\ar@{^{(}->}[d]\ar@{^{(}->}[r]&\\
&&&
}
\]

\section{The associative Incidence algebra of order $d$}
\label{Sec6}


In this section, we want to define the associative incidence algebra of order $d$ for a locally finite partially ordered sets. The initial idea for $d=3$ is: Through three points there exists a unique path belonging to the path algebra. Source and target is not enough for define a unique path, but it is necessary a middle point. Thus, if we consider the multiplication of two paths, it must be an element of the path algebra defined by three elements. 
\[
\xymatrixrowsep{0.1cm}
\xymatrixcolsep{0.8cm}
\xymatrix{
&&&&&&&&\circ\\
&&&&\circ\ar@{==}[d]&&\circ\ar@{->}_<{w_2}_>{w_3}[rru]&&\\
&&\circ\ar@{->}^<{v_2}^>{v_3}[rru]&&\circ\ar@{->}_<{w_1}[rru]&&&&\\
\circ\ar@{->}^<{v_1}[rru]&&&&&&&&
}
\]
Since the middle point appears in both paths, we have to retire the repetition of it. The rule, for $v_3=w_1$, 
\[
(v_1,v_2,v_3)(w_1,w_2,w_3)= (v_1,v_2,w_3)-(v_1,v_3,w_3)+(v_1,w_2,w_3)
\]
gives us the desired. In the general case, and similar as Definition~\ref{Incidence}, we have:

\begin{defin}
Let $\mathfrak P=(X,\leq)$ a locally finite poset. Define the Incidence algebra of order $d$ as
\[
Inc^d(X,\f)=\{f: X^{d}\to \f\ | \ f(x_1,\dots,x_d)=0, \text{if there exists $i$ such that }x_i\not\leq x_{i+1}\},
\]
where
\begin{align*}
(fg)(x_1,\dots,x_d)&=\sum_{\substack{ s<d\\x_s\leq y_{s+1}\leq\dots\leq y_d\\ y_1\leq y_2\leq\dots y_s\leq x_{s+1}}}f(x_1,\dots,x_s,y_{s+1},\dots,y_d)g(y_1,\dots,y_s,x_{s+1},\dots,x_d)\\
&\quad-\sum_{\substack{ s<d-1\\x_s\leq y_{s+1}\leq\dots\leq y_{d-1}\leq x_{s+1}\\ x_{s+1}\leq l_2\leq\dots l_{s+1}\leq x_{s+2}}}\scriptstyle f(x_1,\dots,x_s,y_{s+1},\dots,y_{d-1},x_{s+1})g(x_{s+1},l_2,\dots,l_{s+1},x_{s+2},\dots,x_d)
\end{align*}
for any $x_1\leq\dots\leq x_n$ and $y_d=y_1$.
\end{defin}

Recall that for $d=2$, we recovery the Incidence algebra defined in Definition~\ref{Incidence}. The first property about this algebra is:

\begin{teo}
The algebra $Inc^d(X,\f)$ is an associative unitary algebra.
\end{teo}

\begin{proof}
Consider $\delta_x\in Inc^d(X,\f)$ defined as
\[
\delta_x(x_1,\dots,x_d)=\begin{cases}
1&\text{if } x_i=x,\text{ for any }i\leq d,\\
0&\text{otherwise}.
\end{cases}
\]
Set by $j=\max_{i< d}\{x_j\neq x_{j+1}\}$ and note that
\begin{align*}
(f\delta_{x_d})(x_1,\dots,x_n)&=\sum_{\substack{ s<d\\x_s\leq y_{s+1}\leq\dots\leq y_d\\ y_1\leq y_2\leq\dots y_s\leq x_{s+1}}}f(x_1,\dots,x_s,y_{s+1},\dots,y_d)\delta_{x_d}(y_1,\dots,y_s,x_{s+1},\dots,x_d)\\
&\quad-\sum_{\substack{ s<d-1\\x_s\leq y_{s+1}\leq\dots\leq y_{d-1}\leq x_{s+1}\\ x_{s+1}\leq l_2\leq\dots l_{s+1}\leq x_{s+2}}}\scriptstyle f(x_1,\dots,x_s,y_{s+1},\dots,y_{d-1},x_{s+1})\delta_{x_d}(x_{s+1},l_2,\dots,l_{s+1},x_{s+2},\dots,x_d)\\
&=\sum_{j\leq s<d}f(x_1,\dots,x_{s-1},x_{s},\dots,x_s)+\sum f(x_1,\dots,x_{j-1},y_{j},\dots,y_{d-1},x_s)\\
&\quad-\sum_{j\leq s<d-1}f(x_1,\dots,x_{s-1},x_{s},\dots,x_s)-\sum f(x_1,\dots,x_{j-1},y_{j},\dots,y_{d-1},x_s)\\
&=f(x_1,\dots,x_{d-1},x_{d-1})\\
&=f(x_1,\dots,x_{d-1},x_{d}).
\end{align*}
On the other hand, consider $j=\min_{i<d}\{x_j\neq x_{j+1}\}$ and note that
\begin{align*}
(\delta_{x_1}f)(x_1,\dots,x_n)&=f(x_1,\dots,x_n).
\end{align*}

Define $\Delta_X=\sum_{x\in X}\delta_x$. It is clear that
\[
\Delta_X(x_1,\dots,x_n)=\begin{cases}
1&\text{if there exists $x$ such that for any }i\leq d,\ x_i=x,\\
0&\text{otherwise}.
\end{cases}
\]
Thus, for any $f\in Inc^d(X,\f)$, holds
\[
\Delta_Xf=f\Delta_X=f.
\]
Therefore, $Inc^d(X,\f)$ is a unitary algebra. Now, we will check its associativity: Consider $f,g,h\in Inc^d(X,\f)$ and $x_1\leq\dots\leq x_d$. Then, for any $2<s<d-2$, we have
\begin{align*}
fg(x_1,\dots,x_s,y_{s+1},\dots,y_d)&=\sum_{l<s}f(x_1,\dots,x_l,w_{l+1},\dots,w_d)\scriptstyle g(w_1,\dots,w_l,x_{l+1},\dots,x_s,y_{s+1},\dots,y_d)\\
&\quad+\sum_{l=s}f(x_1,\dots,x_s,w_{s+1},\dots,w_d)g(w_1,\dots,w_s,y_{s+1},\dots,y_d)\\
&\quad+\sum_{s<l<d-1}\scriptstyle f(x_1,\dots,x_s,y_{s+1},\dots,y_l,w_{l+1},\dots,w_d) g(w_1,\dots,w_l,y_{l+1},\dots,y_d)\\
&\quad+\sum_{l=d-1}f(x_1,\dots,x_s,y_{s+1},\dots,y_{d-1},w_d)g(w_1,\dots,w_{d-1},y_d)\\
&\quad-\sum_{l<s-1}\scriptstyle f(x_1,\dots,x_l,w_{l+1},\dots,w_{d-1},x_{l+1}) g(x_{l+1},r_2,\dots,r_{l+1},x_{l+2},\dots,x_s,y_{s+1},\dots,y_d)\\
&\quad-\sum_{l=s-1}f(x_1,\dots,x_{s-1},w_{s},\dots,w_{d-1},x_{s})\scriptstyle g(x_{s},r_2,\dots,r_{s},y_{s+1},\dots,y_d)\\
&\quad-\sum_{l=s}f(x_1,\dots,x_{s},w_{s+1},\dots,w_{d-1},y_{s+1})\scriptstyle g(y_{s+1},r_2,\dots,r_{s},y_{s+2},\dots,y_d)\\
&\quad-\sum_{s<l<d-1}\scriptstyle f(x_1,\dots,x_{s},y_{s+1},\dots,y_l,w_{l+1},\dots,w_{d-1},y_{l+1}) g(y_{l+1},r_2,\dots,r_{l+1},y_{l+2},\dots,y_d).
\end{align*}
Then, running $y_2,\dots,y_d,w_1,\dots,w_d,r_2,\dots,r_d$ we obtain
\begin{align*}
fg(x_1,\dots,x_s,y_{s+1},\dots,y_d)&=\sum_{l<s}f(x_1,\dots,x_l,w_{l+1},\dots,w_d)\scriptstyle g(w_1,\dots,w_l,x_{l+1},\dots,x_s,y_{s+1},\dots,y_d)\\
&\quad+\sum_{l=d-1}f(x_1,\dots,x_s,y_{s+1},\dots,y_{d-1},w_d)g(w_1,\dots,w_{d-1},y_d)\\
&\quad-\sum_{l<s-1}\scriptstyle f(x_1,\dots,x_l,w_{l+1},\dots,w_{d-1},x_{l+1})g(x_{l+1},r_2,\dots,r_{l+1},x_{l+2},\dots,x_s,y_{s+1},\dots,y_d)\\
&\quad-\sum_{l=s-1}f(x_1,\dots,x_{s-1},w_{s},\dots,w_{d-1},x_{s})\scriptstyle g(x_{s},r_2,\dots,r_{s},y_{s+1},\dots,y_d)
\end{align*}

Considering $s=1,\ s=2,\ s=d-2$ and $s=d-1$ we obtain
\begin{align*}
(fg)h(x_1,\dots,x_n)&=\sum_{l<s<d}f(x_1,\dots,x_l,w_{l+1},\dots,w_d)g(w_1,\dots,w_l,x_{l+1},\dots,x_s,y_{s+1},\dots,y_d)\\
&\qquad\qquad h(y_1,\dots,y_s,x_{s+1},\dots,x_d)\\
&\quad+\sum_{s<d}f(x_1,\dots,x_s,y_{s+1},\dots,y_{d-1},w_d)g(w_1,\dots,w_{d-1},y_d)\\
&\qquad\qquad h(y_1,\dots,y_s,x_{s+1},\dots,x_d)\\
&\quad-\sum_{l+1<s<d}\scriptstyle f(x_1,\dots,x_l,w_{l+1},\dots,w_{d-1},x_{l+1})g(x_{l+1},r_2,\dots,r_{l+1},x_{l+2},\dots,x_s,y_{s+1},\dots,y_d)\\
&\qquad\qquad h(y_1,\dots,y_s,x_{s+1},\dots,x_d)\\
&\quad-\sum_{1<s<d}f(x_1,\dots,x_{s-1},w_{s},\dots,w_{d-1},x_{s})g(x_{s},r_2,\dots,r_{s},y_{s+1},\dots,y_d)\\
&\qquad\qquad h(y_1,\dots,y_s,x_{s+1},\dots,x_d)\\
&-\sum_{l<s<d-1}\scriptstyle f(x_1,\dots,x_l,w_{l+1},\dots,w_d)g(w_1,\dots,w_l,x_{l+1},\dots,x_s,y_{s+1},\dots,y_{d-1},x_{s+1})\\
&\qquad\qquad h(x_{s+1},z_2,\dots,z_{s+1},x_{s+2},\dots,x_d)\\
&\quad-\sum_{s<d-1}f(x_1,\dots,x_s,y_{s+1},\dots,y_{d-1},w_d)g(w_1,\dots,w_{d-1},x_{s+1})\\
&\qquad\qquad h(x_{s+1},z_2,\dots,z_{s+1},x_{s+2},\dots,x_d)\\
&\quad+\sum_{l+1<s<d-1}\scriptstyle f(x_1,\dots,x_l,w_{l+1},\dots,w_{d-1},x_{l+1})g(x_{l+1},r_2,\dots,r_{l+1},x_{l+2},\dots,x_s,y_{s+1},\dots,y_{d-1},x_{s+1})\\
&\qquad\qquad h(x_{s+1},z_2,\dots,z_{s+1},x_{s+2},\dots,x_d)\\
&\quad+\sum_{1<s<d-1}\scriptstyle f(x_1,\dots,x_{s-1},w_{s},\dots,w_{d-1},x_{s})g(x_{s},r_2,\dots,r_{s},y_{s+1},\dots,y_{d-1},x_{s+1})\\
&\qquad\qquad h(x_{s+1},z_2,\dots,z_{s+1},x_{s+2},\dots,x_d).
\end{align*}

On the other hand, for any $2<s<d-2$,
\begin{align*}
gh(y_1,\dots,y_s,x_{s+1},\dots,x_d)&=\sum_{l<s}\scriptstyle g(y_1,\dots,y_l,w_{l+1},\dots,w_d)h(w_1,\dots,w_l,y_{l+1},\dots,y_s,x_{s+1},\dots,x_d)\\
&\quad+\sum_{l=s}g(y_1,\dots,y_s,w_{s+1},\dots,w_d)h(w_1,\dots,w_s,x_{s+1},\dots,x_d)\\
&\quad+\sum_{s<l<d-1}\scriptstyle g(y_1,\dots,y_s,x_{s+1},\dots,x_l,w_{l+1},\dots,w_d) h(w_1,\dots,w_l,x_{l+1},\dots,x_d)\\
&\quad+\sum_{l=d-1}g(y_1,\dots,y_s,x_{s+1},\dots,x_{d-1},w_d)h(w_1,\dots,w_{d-1},x_d)\\
&\quad-\sum_{l<s-1}\scriptstyle g(y_1,\dots,y_l,w_{l+1},\dots,w_{d-1},y_{l+1}) h(y_{l+1},r_2,\dots,r_{l+1},y_{l+2},\dots,y_s,x_{s+1},\dots,x_d)\\
&\quad-\sum_{l=s-1}g(y_1,\dots,y_{s-1},w_{s},\dots,w_{d-1},y_{s})\scriptstyle h(y_{s},r_2,\dots,r_{s},x_{s+1},\dots,x_d)\\
&\quad-\sum_{l=s}\scriptstyle g(y_1,\dots,y_{s},w_{s+1},\dots,w_{d-1},x_{s+1})h(x_{s+1},r_2,\dots,r_{s},x_{s+2},\dots,x_d)\\
&\quad-\sum_{s<l<d-1}\scriptstyle g(y_1,\dots,y_{s},x_{s+1},\dots,x_l,w_{l+1},\dots,w_{d-1},x_{l+1}) h(x_{l+1},r_2,\dots,r_{l+1},x_{l+2},\dots,x_d)\\
\end{align*}

In analogous way as the later case, running $y_2,\dots,y_d,w_1,\dots,w_d,r_2,\dots,r_d$ we obtain
\begin{align*}
gh(y_1,\dots,y_s,x_{s+1},\dots,x_d)&=\sum_{l=s}g(y_1,\dots,y_s,w_{s+1},\dots,w_d)h(w_1,\dots,w_s,x_{s+1},\dots,x_d)\\
&\quad+\sum_{s<l<d}g(y_1,\dots,y_s,x_{s+1},\dots,x_l,w_{l+1},\dots,w_d)\scriptstyle h(w_1,\dots,w_l,x_{l+1},\dots,x_d)\\
&\quad-\sum_{l=s}g(y_1,\dots,y_{s},w_{s+1},\dots,w_{d-1},x_{s+1})\scriptstyle h(x_{s+1},r_2,\dots,r_{s+1},x_{s+2},\dots,x_d)\\
&\quad-\sum_{s<l<d-1}\scriptstyle g(y_1,\dots,y_{s},x_{s+1},\dots,x_l,w_{l+1},\dots,w_{d-1},x_{l+1}) h(x_{l+1},r_2,\dots,r_{l+1},x_{l+2},\dots,x_d)\\
\end{align*}

Considering $s=1,\ s=2,\ s=d-2$ and $s=d-1$ we obtain
\begin{align*}
f(gh)(x_1,\dots,x_n)&=\sum_{s<d}f(x_1,\dots,x_s,y_{s+1},\dots,y_d)g(w_1,\dots,w_d)\\
&\qquad\qquad h(z_1,\dots,z_s,x_{s+1},\dots,x_d)\\
&+\sum_{s<l<d}f(x_1,\dots,x_s,y_{s+1},\dots,y_d)g(w_1,\dots,w_s,x_{s+1},\dots,x_l,w_{l+1},\dots,w_d)\\
&\qquad\qquad h(z_1,\dots,z_l,x_{l+1},\dots,x_d)\\
&\quad-\sum_{s<d-1}f(x_1,\dots,x_{s},y_{s+1},\dots,y_{d})g(w_1,w_2,\dots,w_{d-1},x_{s+1})\\
&\qquad\qquad h(x_{s+1},w_2\dots,w_{s+1},x_{s+2},\dots,x_d)\\
&\quad-\sum_{s<l<d-1}f(x_1,\dots,x_s,y_{s+1},\dots,y_{d})\scriptstyle g(w_1,\dots,w_{s},x_{s+1},\dots,x_l,w_{l+1},\dots,w_{d-1},x_{l+1})\\
&\qquad\qquad h(x_{l+1},z_2\dots,z_{l+1},x_{l+2},\dots,x_d)\\
&-\sum_{s<d-1}f(x_1,\dots,x_s,y_{s+1},\dots,y_{d-1},x_{s+1})g(x_{s+1},w_2\dots,w_d)\\
&\qquad\qquad h(z_1,\dots,z_{s+1},x_{s+2},\dots,x_d)\\
&\quad-\sum_{s+1<l<d}\scriptstyle f(x_1,\dots,x_s,y_{s+1},\dots,y_{d-1},x_{s+1}) g(x_{s+1},w_2,\dots,w_{s+1},x_{s+2},\dots,x_l,w_{l+1},\dots,w_d)\\
&\qquad\qquad h(z_1,\dots,z_l,x_{l+1},\dots,x_d)\\
&\quad+\sum_{s<d-2}f(x_1,\dots,x_{s},y_{s+1},\dots,y_{d-1},x_{s+1})g(x_{s+1},w_2,\dots,w_{d-1},x_{s+2})\\
&\qquad\qquad h(x_{s+2},w_2\dots,w_{s+2},x_{s+3},\dots,x_d)\\
&\quad+\sum_{s+1<l<d-1}\scriptstyle f(x_1,\dots,x_s,y_{s+1},\dots,y_{d-1},x_{s+1}) g(x_{s+1},w_2,\dots,w_{s+1},x_{s+2},\dots,x_l,w_{l+1},\dots,w_{d-1},x_{l+1})\\
&\qquad\qquad h(x_{l+1},z_2\dots,z_{l+1},x_{l+2},\dots,x_d)\\
\end{align*}
Comparing $(fg)h(x_1,\dots,x_n)$ and $f(gh)(x_1,\dots,x_n)$ we obtain the result. It means, $Ind^d(X,\f)$ is an associative algebra.
\end{proof}

Now, consider a finite poset and for any $x_1\leq\dots\leq x_d$, define $e_{x_1,\dots, x_d}\in Ind^d(X,\f)$ as
\[
e_{x_1,\dots,x_d}(y_1,\dots,y_d)=\begin{cases}
1&\text{ if } y_i=x_i, \text{ for any }i\leq d,\\
0&\text{ otherwise}.
\end{cases}
\]

\begin{prop}
If $\mathfrak P=(X,\leq)$ is a finite poset, then 
\[
\{e_{x_1,\dots,x_d}\}_{x_1\leq\dots\leq x_d}
\]
is a basis for $Ind^d(X,\f)$.
\end{prop}

\begin{proof}
Clearly, for any $x_1\leq\dots\leq x_d$ we have
\[
f=\sum_{x_1\leq\dots\leq x_d}f(x_1,\dots, x_d)e_{x_1,\dots, x_d}.
\]
\end{proof}

The next result is the analogous for incidence algebras of order $d=2$, which embed the incidence algebra into the upper triangular hypermatrix algebra.

\begin{teo}
If $\mathfrak P=(X,\leq)$ is a finite poset such that $|X|=m$ for some $m>0$. Then, for any $d>1$, the algebra $Ind^d(X,\f)$ is isomorphic to a subalgebra of the upper triangular hypermatrix algebra of order $d$.
\end{teo}

\begin{proof}
Since $|X|<\infty$, it is possible to enumerate $X$ in the following way: $x_i\leq x_j$ then $i\leq j$ for all $1\leq 1,j\leq m$. Let $d>1$ and consider $x_1\leq \dots\leq x_d$. Then, define 
\[
\phi:Ind^d(X,\f)\to \mathfrak {Uh}^d(m,\f)
\]
such that $\phi(e_{x_{i_1},\dots, x_{i_d}})=E_{i_1,\dots,i_d}$. Recall that
\begin{align*}
e_{x_{1},\dots, x_{d}}e_{y_{1},\dots, y_{d}}(z_1,\dots,z_d)&=\sum_{s<d}\scriptstyle e_{x_{1},\dots, x_{d}}(z_1,\dots,z_s,w_{s+1},\dots,w_d)e_{y_{1},\dots, y_{d}}(w_1,\dots,w_s,z_{s+1},\dots,z_d)\\
&\quad-\sum_{s<d-1}\scriptstyle e_{x_{1},\dots, x_{d}}(z_1,\dots,z_s,w_{s+1},\dots,w_{d-1},z_{s+1})e_{y_{1},\dots, y_{d}}(z_{s+1},r_2,\dots,r_{s+1},z_{s+2},\dots,z_d)\\
&=\sum_{s<d}\scriptstyle e_{x_{1},\dots, x_{d}}(z_1,\dots,z_s,x_{s+1},\dots,x_d)e_{y_{1},\dots, y_{d}}(y_1,\dots,y_s,z_{s+1},\dots,z_d)\\
&\quad-\sum_{s<d-1}\scriptstyle e_{x_{1},\dots, x_{d}}(z_1,\dots,z_s,x_{s+1},\dots,x_{d-1},z_{s+1})e_{y_{1},\dots, y_{d}}(z_{s+1},y_2,\dots,y_{s+1},z_{s+2},\dots,z_d)\\
\end{align*}
Note that 
\[
e_{x_{1},\dots, x_{d}}(z_1,\dots,z_s,x_{s+1},\dots,x_d)e_{y_{1},\dots, y_{d}}(y_1,\dots,y_s,z_{s+1},\dots,z_d)=e_{x_{1},\dots, x_{s},y_{s+1},\dots,y_{d}}(z_1,\dots,z_d).
\]
Therefore,
\begin{align*}
e_{x_{1},\dots, x_{d}}e_{y_{1},\dots, y_{d}}(z_1,\dots,z_d)&=\sum_{s<d}e_{x_{1},\dots, x_{s},y_{s+1},\dots,y_{d}}(z_1,\dots,z_d)\\
&\quad-\sum_{s<d-1}e_{x_{1},\dots, x_{s},y_1,y_{s+2},\dots,y_{d}}(z_1,\dots,z_d)\\
&=\bigg(\sum_{s<d}e_{x_{1},\dots, x_{s},y_{s+1},\dots,y_{d}}\\
&\quad-\sum_{s<d-1}e_{x_{1},\dots, x_{s},y_1,y_{s+2},\dots,y_{d}}\bigg)(z_1,\dots,z_d)
\end{align*}
Then,
\begin{align*}
\phi(e_{x_{1},\dots, x_{d}}e_{y_{1},\dots, y_{d}})&=\sum_{s<d}E_{x_{1},\dots, x_{s},y_{s+1},\dots,y_{d}}\\
&\quad-\sum_{s<d-1}E_{x_{1},\dots, x_{s},y_1,y_{s+2},\dots,y_{d}}\\
&=E_{x_{1},\dots, x_{d}}E_{y_{1},\dots, y_{d}}\\
&=\phi(e_{x_{1},\dots, x_{d}})\phi(e_{y_{1},\dots, y_{d}}).
\end{align*}

\end{proof}

\section{Acknowledgments}

This study was financed in part by the Coordena\c{c}\~ao de Aperfei\c{c}oamento de Pessoal de N\'ivel Superior - Brasil (CAPES) - Finance Code 001.

\bibliographystyle{amsplain}
\bibliography{biblio}

\end{document}